\documentclass[11pt,twoside]{amsart}
\usepackage{prefix}
\DeclareMathOperator{\Rec}{Rec}

\title{Height one alcoved polyhedra and semiacyclic sets of roots}
 \author{SuHo Oh}
 \address{Texas State University}
 \email{suhooh@txstate.edu}
\date{December 2026}

\begin{document}

\begin{abstract}
Postnikov and Stanley described the regions of the Linial arrangement using semiacyclic tournaments. We extend this description to all root systems. A set $S$ of positive roots gives a polyhedron defined by $(a,x) \geq 1$ for $a \in S$ and $(a,x) \leq 1$ for the remaining positive roots. We call it a height one alcoved polyhedron, after the alcoved polytopes of Lam and Postnikov. We say that $S$ is semiacyclic if there is no relation $a+b = c+d$ with $a,b \in S$ and with $c,d$ positive roots outside $S$ or zero. Our main result is that the polyhedron is full dimensional if and only if $S$ is semiacyclic. We give two applications. First, encoding $S$ as a directed graph on a set of weights, we get that $S$ is semiacyclic if and only if this graph has no ascending cycle of length $3$ or $4$, as for tournaments. The same graph tells us that the region of $S$ is bounded if and only if each of its connected components is strongly connected, extending a result of Hetyei to all types. Second, being semiacyclic is the same as being $2$-asummable in threshold logic, so our result characterizes the threshold functions on these sets of roots.
\end{abstract}

\maketitle

\section{Introduction}
\label{sec:intro}

A \emph{tournament} on $[n] = \{1,\dots,n\}$ is an orientation of the complete graph $K_n$. In other words, each of its edges is oriented in one of the two possible ways. Tournaments record the outcome of a match between each pair of combatants. A point $x \in \mathbb{R}^n$ with distinct coordinates naturally gives the tournament with $i \rightarrow j$ whenever $x_i > x_j$. This tournament only depends on the chamber of the \emph{braid arrangement} $\{x_i = x_j : 1 \leq i < j \leq n\}$ that contains $x$, and the tournaments obtained this way are exactly the \emph{acyclic} ones, those without directed cycles. Greene and Zaslavsky observed that the regions of the graphical arrangement of a graph correspond to the acyclic orientations of the graph \cite[Proposition~2.5 and Corollary~2.3]{Stanley07}. A tournament is acyclic if and only if it contains no cycle of length $3$.

The \emph{Linial arrangement} consists of the hyperplanes
\[
  x_i - x_j = 1, \qquad 1 \leq i < j \leq n.
\]
This arrangement was first studied by Linial and Ravid, who computed the number of its regions for $n \leq 9$. Based on their data, Stanley conjectured that this number equals the number of alternating trees on $n+1$ vertices, which were studied in \cite{Postnikov97b}. Postnikov proved this conjecture \cite[Theorem~8.2]{Postnikov-Stanley00}. Athanasiadis gave another proof by computing the characteristic polynomial of the arrangement \cite[Theorem~4.2]{Athanasiadis96}.

Postnikov and Stanley described the regions using semiacyclic tournaments. From a point $x$ on none of the hyperplanes, we create a tournament by $i \rightarrow j$ for $i<j$ if $x_i - x_j > 1$, and $j \rightarrow i$ otherwise. For $i < j$, call an arc $i \rightarrow j$ an \emph{ascent} and an arc $j \rightarrow i$ a \emph{descent}. A directed cycle is \emph{ascending} if it contains at least as many ascents as descents, and a tournament is \emph{semiacyclic} if it contains no ascending cycle. The tournaments of the regions of the Linial arrangement are exactly the semiacyclic tournaments \cite[Proposition~8.5]{Postnikov-Stanley00}. Moreover, they showed that a tournament is semiacyclic if and only if it contains no ascending cycle of length $3$ or $4$ \cite[Theorem~8.6]{Postnikov-Stanley00}, similar to how length $3$ cycles are used to characterize acyclic tournaments.

Numerous interesting follow-up results have appeared on this topic. Hopkins and Perkinson described the regions of bigraphical arrangements by partial orientations of a graph \cite{Hopkins-Perkinson16}. Bernardi gave bijections between the regions of deformations of the braid arrangement, the Linial arrangement among them, and families of trees \cite{Bernardi18}. Hetyei showed that a system of inequalities $m_{ij} < x_i - x_j < M_{ij}$ has a solution if and only if the associated weighted digraph has no cycle of nonnegative weight \cite[Theorem~3.5]{Hetyei25}, which extends the description of Postnikov and Stanley to deformations of the braid arrangement. He also showed that the bounded regions of the Linial arrangement correspond to the strongly connected semiacyclic tournaments \cite[Corollary~3.12]{Hetyei25}, which gives a new answer to a question of Athanasiadis \cite[p.~217]{Athanasiadis96}. For a larger family of deformations he showed that it is enough to exclude cycles of length at most $4$ \cite[Theorem~6.4]{Hetyei25}. We refer the reader to \cite{Athanasiadis00} for a survey on deformations of Coxeter arrangements.

Much less is known for other root systems. Athanasiadis computed the number of regions of the analogue of the Linial arrangement for the root systems of types $B_n$, $C_n$ and $D_n$, and asked for combinatorial interpretations of these numbers similar to the one in type $A_{n-1}$ \cite[\S 6, Remark~2]{Athanasiadis99}. For type $C_n$ a bijection with a family of trees was given by Cao \cite[Corollary~3.5.2]{Cao23}.

In this paper we extend the result of Postnikov and Stanley to all root systems. Let $\Phi$ be a finite crystallographic root system and let $E$ be a set of roots, for instance the set of positive roots. The hyperplanes $(a,x) = 1$ for $a \in E$ form an analogue of the Linial arrangement. Each region lies on one side of every hyperplane, so it is labeled by a subset $S$ of $E$. The region of $S$ is the interior of the polyhedron
\[
  P^E_S = \{x : (a,x) \geq 1 \text{ for } a \in S,\ (a,x) \leq 1 \text{ for } a \in E \setminus S\}.
\]
This polyhedron is a union of faces of alcoves of the affine Coxeter arrangement, like the alcoved polytopes of Lam and Postnikov \cite{Lam-Postnikov07,Lam-Postnikov18}. Since it may be unbounded and only uses hyperplanes of level $1$, we call it a \emph{height one alcoved polyhedron}. As for alcoved polytopes, we ask for which sets $S$ this polyhedron is full dimensional.

We call $S$ \emph{semiacyclic} in $E$ if there is no relation $a+b=c+d$ with $a,b \in S$ and $c,d \in (E \setminus S) \cup \{0\}$. When $E$ is the set of positive roots of type $A_{n-1}$, this recovers the semiacyclic tournaments exactly (see \cref{sec:tournaments}), so this is the natural root theoretic generalization that we present. Our main result holds for any parabolic subset $E$ of $\Phi$ (see \cref{subsec:positive}), for instance the set of positive roots or $\Phi$ itself.

\begin{theorem*}[\cref{thm:mainA}]
Let $E$ be a parabolic subset of $\Phi$ and $S \subseteq E$. Then the polyhedron $P^E_S$ is full dimensional if and only if $S$ is semiacyclic in $E$.
\end{theorem*}

We give two applications of the main result. The first is an analogue of the tournaments of Postnikov and Stanley for every irreducible root system. For a subset $S$ of the positive roots we define a directed graph whose vertices are weights. We show that $S$ is semiacyclic if and only if this graph has no ascending cycle of length $3$ or $4$, as for tournaments in type $A$ (\cref{thm:W}). We also show that the region of $S$ is bounded if and only if every connected component of this graph is strongly connected (\cref{cor:bounded}). This extends the result of Hetyei on the bounded regions of the Linial arrangement to all irreducible root systems. More generally, the arcs that lie on a cycle determine the dimension of the recession cone of the region (\cref{prop:cone}).

The second application is to threshold logic, a topic in the theory of digital circuits. A Boolean function is a \emph{threshold function} if a hyperplane separates the points where it is $1$ from the points where it is $0$. By a theorem of Chow and Elgot, a Boolean function is a threshold function if and only if it is $k$-asummable for every $k$ \cite{Chow61,Elgot61}, see \cite[Theorem~4]{Lozin-Razgon-Zamaraev-Zamaraeva-Zolotykh17} and \cite[Theorem~2.3]{Chiarelli-Milanic19}. We replace the cube by a set of roots together with the origin. Then being $2$-asummable is exactly our semiacyclic condition. Hence the main result says that on a parabolic subset the $2$-asummable functions are exactly the threshold functions. We show the same for the roots of a parabolic subset that lie on a hyperplane $(a,p) = k$ with $k \geq 0$ (\cref{thm:slice}).

The paper is organized as follows. In \cref{sec:prelim} we recall the background on root systems and a form of Gordan's theorem. In \cref{sec:main} we define semiacyclic sets and prove the main result. In \cref{sec:tournaments} we generalize the tournaments using weights, and use them to study bounded regions. In \cref{sec:threshold} we relate semiacyclic sets to threshold functions. Finally \cref{sec:questions} contains further questions.

\section{Preliminaries}
\label{sec:prelim}

\subsection{Root systems}
\label{subsec:roots}

Throughout the paper, $V$ is a real vector space with inner product $(\cdot,\cdot)$ and $\Phi$ is a finite reduced crystallographic root system in $V$. In other words, $\Phi$ is a finite set of nonzero vectors that spans $V$ such that for all $a,b \in \Phi$ we have
\begin{enumerate}
    \item $\Phi \cap \mathbb{R}a = \{a,-a\}$,
    \item $s_a(b) \in \Phi$, and
    \item $\dfrac{2(a,b)}{(a,a)} \in \mathbb{Z}$,
\end{enumerate}
where
\[
  s_a(x) := x - \frac{2(a,x)}{(a,a)}\,a
\]
is the reflection in the hyperplane orthogonal to $a$. The elements of $\Phi$ are called \emph{roots}. The group $W$ generated by the reflections $s_a$ for $a \in \Phi$ is finite, and is called the \emph{Weyl group} of $\Phi$. We say $\Phi$ is \emph{irreducible} if it is not the union of two nonempty subsets that are orthogonal to each other. We follow the terminology of \cite{Oh-Richmond26,Gimenez-Oh26}. For more details, we refer the reader to \cite{Bourbaki07,Humphreys90}.

To each $a \in \Phi$ and $k \in \mathbb{Z}$, there is the corresponding hyperplane given by
\[
  H_{a,k} := \{x \in V : (a,x) = k\}.
\]
We write $H_a$ for $H_{a,0}$. Note that $H_a = H_{-a}$. We call $\{x \in V : (a,x) > 0\}$ the \emph{positive side} of $H_a$ with respect to $a$ (the side $a$ points into). The collection $\A$ of the hyperplanes $H_a$ for $a \in \Phi$ is called the \emph{Coxeter arrangement} of $\Phi$. The \emph{chambers} of $\A$ are the connected components of $V \setminus \bigcup_{a} H_a$. We follow \cite[Chapter~2]{Orlik-Terao92} and \cite[\S 3.11]{Stanley12} for terminology on hyperplane arrangements.

A subset $X$ of $\Phi$ is \emph{closed} if $a,b \in X$ and $a+b \in \Phi$ imply $a+b \in X$ as well ($a=b$ is allowed).

One particularly important family of root systems is the following. Let $e_1,\dots,e_n$ be the standard basis of $\mathbb{R}^n$ and let $V$ be the subspace of points whose coordinates sum to zero. Then
\[
  \Phi = \{e_i - e_j : 1 \leq i \neq j \leq n\}
\]
is a root system in $V$, referred to as the root system of type $A_{n-1}$. The reflection $s_{e_i-e_j}$ swaps the $i$-th and the $j$-th coordinates, so $W$ is the symmetric group $\mathfrak{S}_n$. The hyperplane $H_{e_i-e_j}$ is given by $x_i = x_j$, so $\A$ is the braid arrangement. The hyperplanes $H_{a,1}$ for $a = e_i - e_j$ with $i<j$ are the hyperplanes $x_i - x_j = 1$ of the Linial arrangement. In the examples we will also use the root system
\[
  \Phi = \{\pm e_i \pm e_j : 1 \leq i < j \leq n\} \cup \{\pm e_i : 1 \leq i \leq n\}
\]
in $\mathbb{R}^n$, referred to as the root system of type $B_n$.

We will use the following two facts on sums of roots.

\begin{lemma}[{\cite[Ch.~VI, \S 1, no.~3, Th\'eor\`eme~1 and its Corollaire]{Bourbaki07}}]
\label{lem:F1}
For roots $\alpha,\beta$ we have that $(\alpha,\beta)>0$ implies either $\alpha-\beta \in \Phi$ or $\alpha=\beta$. Similarly, $(\alpha,\beta)<0$ implies either $\alpha+\beta \in \Phi$ or $\alpha=-\beta$.
\end{lemma}

\begin{lemma}[{\cite[Lemma~2.1(ii)]{Athanasiadis05}}]
\label{lem:L21}
If $a_1,\dots,a_k$ are roots and $a = a_1 + \dots + a_k$ is a root, then $a_1 = a$ or $a_1 +a_i \in \Phi \cup \{0\}$ for some $i \geq 2$.
\end{lemma}

As noted in \cite[p.~182]{Athanasiadis05}, this lemma follows from the results of Sommers \cite[\S 3]{Sommers05}, see also \cite[Lemma~2.3]{Panyushev04b}. The root system is assumed to be irreducible there. However, the proof given in \cite[p.~182]{Athanasiadis05} only uses \cref{lem:F1}, so the lemma holds for any $\Phi$.

\subsection{Positive systems and parabolic subsets}
\label{subsec:positive}

A \emph{simple system} of $\Phi$ is a basis $\Delta$ of $V$ such that every root is a linear combination of $\Delta$ whose coefficients are all nonnegative or all nonpositive. Simple systems exist \cite[\S 1.3]{Humphreys90}. Since $\Phi$ is crystallographic, the coefficients are integers \cite[\S 2.9]{Humphreys90}.

Throughout the paper we fix a simple system $\Delta$, whose elements we call \emph{simple roots}. The roots whose coefficients are nonnegative are the \emph{positive roots}, and we write $\Phi^+$ for the set of positive roots. We have $\Phi = \Phi^+ \sqcup (-\Phi^+)$. We set
\[
  C := \{x \in V : (a,x) > 0 \text{ for all } a \in \Phi^+\}.
\]
The chambers of $\A$ are exactly the sets $wC$ for $w \in W$ \cite[\S 1.12]{Humphreys90}. We call the sets $w\Phi^+$ for $w \in W$ the \emph{positive systems} of $\Phi$. The positive system $w\Phi^+$ consists of the roots $a$ with $(a,x) > 0$ for $x \in wC$, and it has the simple system $w\Delta$. So for any point $y$ that lies on none of the hyperplanes of $\A$, the set $\{a \in \Phi : (a,y) > 0\}$ is a positive system.

Pairing with a point of $C$ shows that a nonempty sum of positive roots is nonzero, and a root obtained that way is again positive. Let $\operatorname{cone}_{\mathbb{Z}}^+(\Phi^+)$ denote the set of nonnegative integer combinations of positive roots (including $0$). We write $a \leq b$ if $b-a \in \operatorname{cone}_{\mathbb{Z}}^+(\Phi^+)$. This is a partial order on $V$. An \emph{ideal} of $\Phi^+$ (in the sense of Lie theory) is a subset $I \subseteq \Phi^+$ such that $d \in I$, $c \in \Phi^+$ and $d + c \in \Phi$ imply $d + c \in I$. For $S \subseteq \Phi^+$, the \emph{upper order ideal} generated by $S$ (in the sense of posets) is the set of $c \in \Phi^+$ such that $s \leq c$ for some $s \in S$.

A subset $E$ of $\Phi$ is \emph{parabolic} if it is closed and $E \cup (-E) = \Phi$.
For any $y \in V$ the set $\{a \in \Phi : (a,y) \geq 0\}$ is parabolic. We will show that every parabolic subset is of this form as well. If $E$ is parabolic then there is some $w \in W$ and a subset $\Sigma$ of $w\Delta$ such that $E$ is the union of $w\Phi^+$ and the set of roots that are linear combinations of $\Sigma$ with nonpositive integer coefficients \cite[Ch.~VI, \S 1, no.~7, Proposition~20]{Bourbaki07}. Since $w\Delta$ is a basis of $V$ and positively generates $w\Phi^+$, we can take a point $y_E$ with $(\gamma,y_E) = 0$ for $\gamma \in \Sigma$ and $(\gamma,y_E) = 1$ for $\gamma \in w\Delta \setminus \Sigma$, and we get
\[
  E = \{a \in \Phi : (a,y_E) \geq 0\}.
\]

Whenever a parabolic subset $E$ is given, we fix a point $y_E$ with $E = \{a \in \Phi : (a,y_E) \geq 0\}$. Every positive system is parabolic, and so is $\Phi$ itself (take $y_E = 0$).

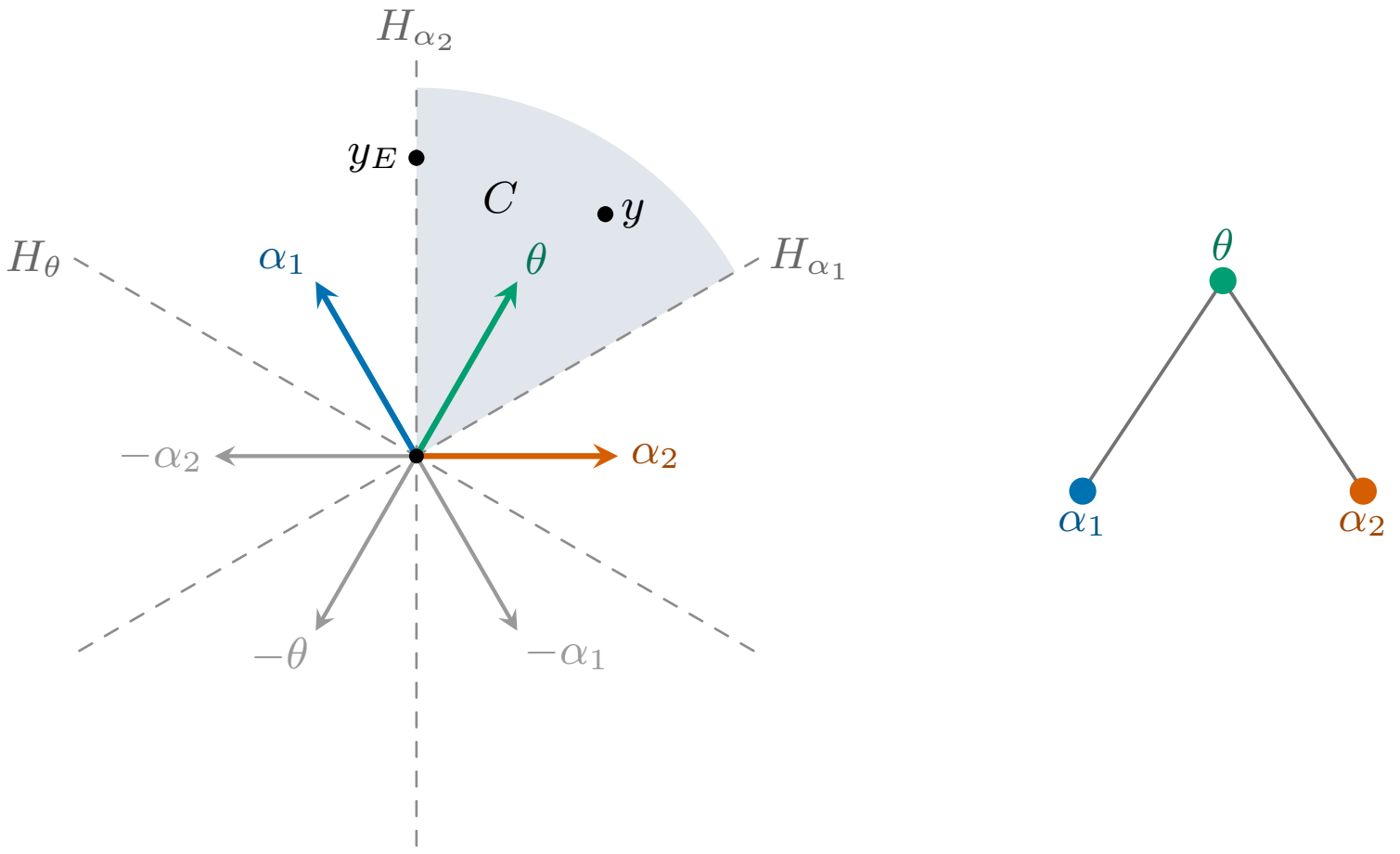
\begin{figure}[ht]
  \centering
\begin{tikzpicture}[scale=1.25, >=stealth, line cap=round, line join=round]
  \definecolor{rootA}{RGB}{0,114,178}
  \definecolor{rootB}{RGB}{213,94,0}
  \definecolor{rootC}{RGB}{0,158,115}
  \definecolor{regtint}{RGB}{120,140,170}
  \fill[regtint, opacity=0.22] (0,0) -- (30:2.1) arc (30:90:2.1) -- cycle;
  \foreach \t in {30,90,150} \draw[black!45, dashed, line width=0.5pt] (\t:2.25) -- (\t+180:2.25);
  \node[font=\footnotesize, black!60, right, inner sep=2pt] at (30:2.25) {$H_{\alpha_1}$};
  \node[font=\footnotesize, black!60, above, inner sep=2pt] at (90:2.25) {$H_{\alpha_2}$};
  \node[font=\footnotesize, black!60, left, inner sep=2pt] at (150:2.25) {$H_{\theta}$};
  \draw[->, black!40, thick] (0,0) -- (180:1.15) node[left, inner sep=2pt, font=\footnotesize] {$-\alpha_2$};
  \draw[->, black!40, thick] (0,0) -- (240:1.15) node[below left, inner sep=1pt, font=\footnotesize] {$-\theta$};
  \draw[->, black!40, thick] (0,0) -- (300:1.15) node[below right, inner sep=1pt, font=\footnotesize] {$-\alpha_1$};
  \draw[->, rootB, very thick] (0,0) -- (0:1.15) node[right, inner sep=2pt, font=\footnotesize, rootB!75!black] {$\alpha_2$};
  \draw[->, rootC, very thick] (0,0) -- (60:1.15) node[above right, inner sep=1pt, font=\footnotesize, rootC!75!black] {$\theta$};
  \draw[->, rootA, very thick] (0,0) -- (120:1.15) node[above left, inner sep=1pt, font=\footnotesize, rootA!75!black] {$\alpha_1$};
  \fill (0,0) circle (1.2pt);
  \fill (52:1.75) circle (1.3pt) node[right, inner sep=3pt, font=\footnotesize] {$y$};
  \node[font=\footnotesize] at (72:1.55) {$C$};
  \fill (90:1.7) circle (1.3pt) node[left, inner sep=3pt, font=\footnotesize] {$y_E$};
  \begin{scope}[shift={(4.6,-0.2)}]
    \coordinate (a1) at (-0.8,0);
    \coordinate (a2) at (0.8,0);
    \coordinate (th) at (0,1.2);
    \draw[black!55, line width=0.7pt] (a1) -- (th) -- (a2);
    \fill[rootA] (a1) circle (2.2pt);
    \fill[rootB] (a2) circle (2.2pt);
    \fill[rootC] (th) circle (2.2pt);
    \node[font=\footnotesize, rootA!75!black, below, inner sep=4pt] at (a1) {$\alpha_1$};
    \node[font=\footnotesize, rootB!75!black, below, inner sep=4pt] at (a2) {$\alpha_2$};
    \node[font=\footnotesize, rootC!75!black, above, inner sep=4pt] at (th) {$\theta$};
  \end{scope}
\end{tikzpicture}
  \caption{The root system of type $A_2$. On the left, the dashed lines are the hyperplanes of $\A$. The shaded region is the chamber $C$ of $\Phi^+ = \{\alpha_1,\alpha_2,\theta\}$, and $y$ is a point of it. The point $y_E$ lies on $H_{\alpha_2}$ and gives the parabolic subset $E = \Phi^+ \cup \{-\alpha_2\}$. On the right is the Hasse diagram of $\Phi^+$ with the order $\leq$.}
  \label{fig:rootsA2}
\end{figure}

\begin{example}
\label{ex:rootsA2}
Let $\Phi$ be of type $A_2$. It has $6$ roots, and $\A$ consists of $3$ lines that cut the plane into $6$ chambers (\cref{fig:rootsA2}). We take the simple system $\Delta = \{\alpha_1,\alpha_2\}$ with $\alpha_1 = e_1-e_2$ and $\alpha_2 = e_2-e_3$. Then $\Phi^+ = \{\alpha_1,\alpha_2,\theta\}$ with $\theta = \alpha_1+\alpha_2 = e_1-e_3$, and we have $\alpha_1 \leq \theta$ and $\alpha_2 \leq \theta$ (\cref{fig:rootsA2}, right). The ideals of $\Phi^+$ are
\[
  \emptyset,\quad \{\theta\},\quad \{\alpha_1,\theta\},\quad \{\alpha_2,\theta\},\quad \Phi^+.
\]
The set $\{\alpha_1\}$ is not an ideal of $\Phi^+$ since $\alpha_1 + \alpha_2 = \theta$.

Now take $y_E$ on the line $H_{\alpha_2}$ as in the figure. Then
\[
  E = \{a \in \Phi : (a,y_E) \geq 0\} = \{\alpha_1,\alpha_2,\theta,-\alpha_2\}
\]
is a parabolic subset that is not a positive system.
\end{example}

\subsection{Gordan's theorem}
\label{subsec:gordan}

\begin{lemma}[{cf. \cite[\S 7.8, (31)]{Schrijver86}}]
\label{lem:F2}
Let $v_1,\dots,v_m$ be vectors of $V$ that have rational coordinates with
respect to some basis of a subspace containing them. Then exactly one of the
following holds.
\begin{enumerate}
\item There is some $x \in V$ such that $(v_j,x)>0$ for all $j$.
\item There are nonnegative integers $t_1,\dots,t_m$, not all zero, such that
$t_1v_1+\dots+t_mv_m=0$.
\end{enumerate}
\end{lemma}

\begin{proof}
Write $v_j=\sum_i a_{ij}b_i$ in the given basis, with $A=(a_{ij})$ rational. By Gordan's theorem \cite[\S 7.8, (31)]{Schrijver86}, which holds over $\mathbb{Q}$ \cite[p.~85]{Schrijver86}, either $yA>0$ for some rational row vector $y$, or $At=0$ for some rational $t \gneq 0$. In the first case take $x$ in the span of the $b_i$ with $(b_i,x)=y_i$ for all $i$. Then $(v_j,x)=(yA)_j>0$, which is (1). In the second case clear denominators to get (2). Both cannot hold, since then
\[
  0=\Bigl(\sum_j t_jv_j,x\Bigr)=\sum_j t_j(v_j,x)>0. \qedhere
\]
\end{proof}

\begin{remark}
\label{rem:F2roots}
The simple system $\Delta$ is a basis of $V$, and every root is an integer combination of $\Delta$. Hence \cref{lem:F2} applies to every family of integer combinations of roots.
\end{remark}

\section{Semiacyclic sets and alcoved polyhedra}
\label{sec:main}

\subsection{The polyhedron of a subset}
\label{subsec:polyhedron}

Let $E$ be any subset of $\Phi$. For any subset $S \subseteq E$ we set
\[
  G := \{s - t \in \Phi : s \in S,\ t \in (E \cup \{0\}) \setminus S\}.
\]
Note that $S \subseteq G$, by taking $t = 0$.
We also set
\[
  P^E_S := \{x \in V : (a,x) \geq 1 \text{ for } a \in S,\
                         (a,x) \leq 1 \text{ for } a \in E \setminus S\},
\]
and we write $\mathring{P}^E_S$ for the interior of $P^E_S$.
The hyperplanes $H_{a,k}$ for $a \in \Phi$ and $k \in \mathbb{Z}$ form the affine Coxeter arrangement, and they cut $V$ into alcoves. Lam and Postnikov call a convex polytope an \emph{alcoved polytope} if it is a union of faces of alcoves \cite[Definition~3.3]{Lam-Postnikov18}, see also \cite{Lam-Postnikov07}. The set $P^E_S$ is a polyhedron of this kind, possibly unbounded, and it only uses hyperplanes with $k = 1$. We call $P^E_S$ the \emph{height one alcoved polyhedron} of $S$, or simply the alcoved polyhedron of $S$. It is \emph{full dimensional} if it has nonempty interior. Since every inequality defining $P^E_S$ comes from a nonzero vector, the interior is given by the strict inequalities:
\[
  \mathring{P}^E_S = \{x \in V : (a,x) > 1 \text{ for } a \in S,\
                         (a ,x) < 1 \text{ for } a \in E \setminus S\}.
\]

\begin{definition}
\label{def:semiacyclic}
A subset $S \subseteq E$ is \emph{semiacyclic} in $E$ if there are no $a,b \in S$ and $c,d \in (E \cup \{0\}) \setminus S$ with $a+b = c+d$ ($a=b$ and $c=d$ are allowed).
\end{definition}

The following remark tells us that we may assume that $w$ is the identity when we are dealing with a positive system $w\Phi^+$.

\begin{remark}
\label{rem:W}
Let $w \in W$. Since $w$ preserves the inner product and maps $\Phi$ to itself, replacing $E$ and $S$ by $w(E)$ and $w(S)$ replaces $G$ and $P^E_S$ by $w(G)$ and $w(P^E_S)$ respectively. In particular, $S$ is semiacyclic in $E$ if and only if $w(S)$ is semiacyclic in $w(E)$, and $P^E_S$ is full dimensional if and only if $P^{w(E)}_{w(S)}$ is. If $E$ is parabolic with the point $y_E$, then $w(E)$ is parabolic with the point $w(y_E)$.
\end{remark}

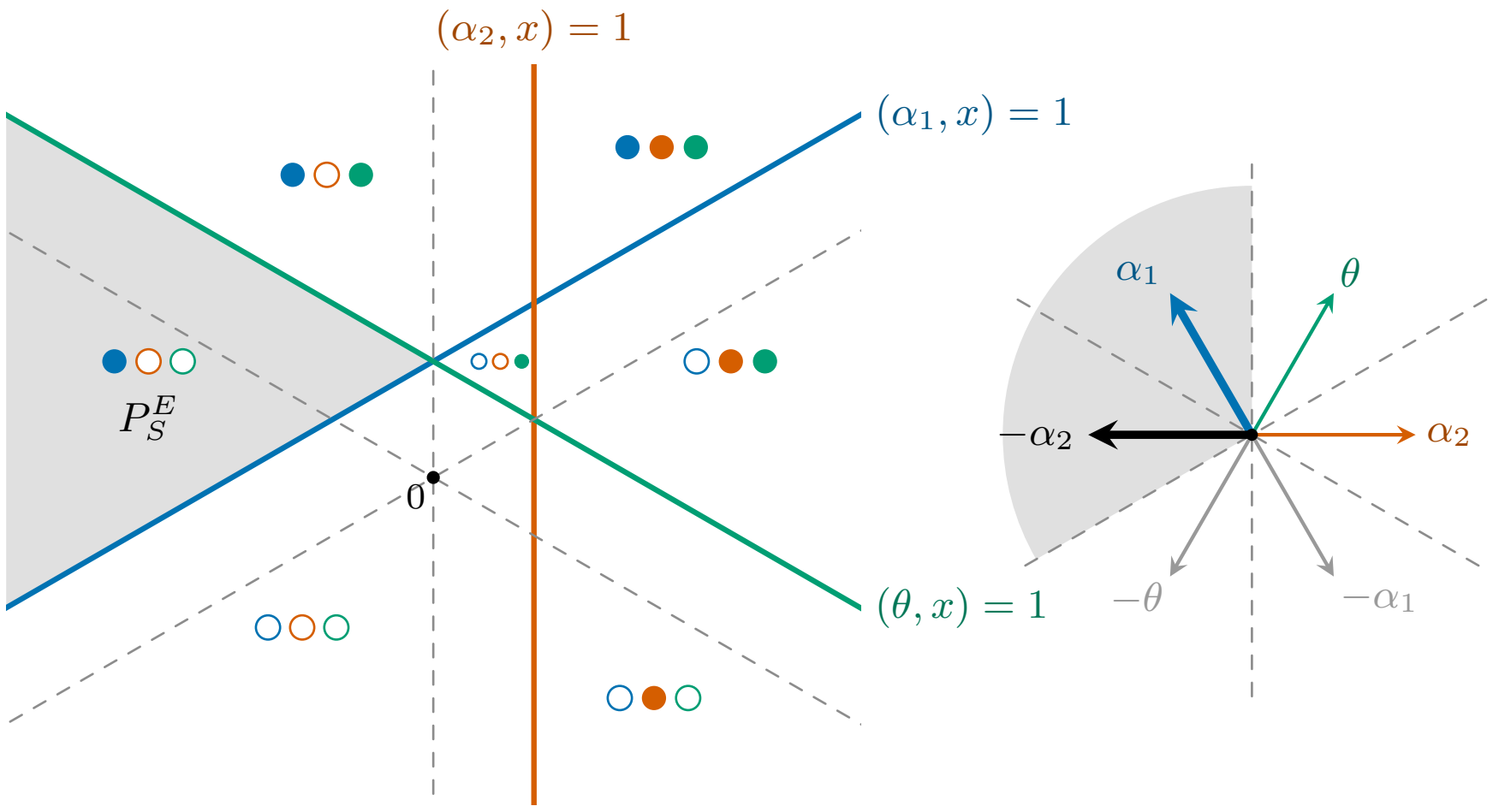
\begin{figure}[ht]
  \centering
\begin{tikzpicture}[scale=1.1, >=stealth, line cap=round, line join=round]
  \definecolor{rootA}{RGB}{0,114,178}
  \definecolor{rootB}{RGB}{213,94,0}
  \definecolor{rootC}{RGB}{0,158,115}
  \definecolor{rootD}{RGB}{204,121,167}
  \fill[black!12] (-3.000,2.549) -- (-3.000,-0.916) -- (0.000,0.816) -- cycle;
  \begin{scope}
    \clip (-3.000,-2.300) rectangle (3.000,2.900);
    \draw[rootA, very thick] (10.039,6.612) -- (-10.746,-5.388);
    \draw[rootB, very thick] (0.707,-12.000) -- (0.707,12.000);
    \draw[rootC, very thick] (10.746,-5.388) -- (-10.039,6.612);
    \draw[black!45, dashed, line width=0.5pt] (10.392,6.000) -- (-10.392,-6.000);
    \draw[black!45, dashed, line width=0.5pt] (0.000,-12.000) -- (-0.000,12.000);
    \draw[black!45, dashed, line width=0.5pt] (10.392,-6.000) -- (-10.392,6.000);
  \end{scope}
  \node[rootA!75!black, font=\footnotesize, right, inner sep=3pt] at (3.000,2.549) {$(\alpha_1,x)=1$};
  \node[rootB!75!black, font=\footnotesize, above, inner sep=3pt] at (0.707,2.900) {$(\alpha_2,x)=1$};
  \node[rootC!75!black, font=\footnotesize, right, inner sep=3pt] at (3.000,-0.916) {$(\theta,x)=1$};
  \fill (0,0) circle (1.3pt) node[below left, inner sep=1.5pt, font=\scriptsize] {$0$};
  \draw[rootA, line width=0.5pt, fill=white] (-1.161,-1.054) circle (0.085);
  \draw[rootB, line width=0.5pt, fill=white] (-0.921,-1.054) circle (0.085);
  \draw[rootC, line width=0.5pt, fill=white] (-0.681,-1.054) circle (0.085);
  \fill[rootA] (-2.240,0.816) circle (0.085);
  \draw[rootB, line width=0.5pt, fill=white] (-2.000,0.816) circle (0.085);
  \draw[rootC, line width=0.5pt, fill=white] (-1.760,0.816) circle (0.085);
  \draw[rootA, line width=0.5pt, fill=white] (1.310,-1.550) circle (0.085);
  \fill[rootB] (1.550,-1.550) circle (0.085);
  \draw[rootC, line width=0.5pt, fill=white] (1.790,-1.550) circle (0.085);
  \draw[rootA, line width=0.5pt, fill=white] (0.321,0.816) circle (0.052);
  \draw[rootB, line width=0.5pt, fill=white] (0.471,0.816) circle (0.052);
  \fill[rootC] (0.621,0.816) circle (0.052);
  \fill[rootA] (-0.988,2.127) circle (0.085);
  \draw[rootB, line width=0.5pt, fill=white] (-0.748,2.127) circle (0.085);
  \fill[rootC] (-0.508,2.127) circle (0.085);
  \draw[rootA, line width=0.5pt, fill=white] (1.850,0.816) circle (0.085);
  \fill[rootB] (2.090,0.816) circle (0.085);
  \fill[rootC] (2.330,0.816) circle (0.085);
  \fill[rootA] (1.364,2.321) circle (0.085);
  \fill[rootB] (1.604,2.321) circle (0.085);
  \fill[rootC] (1.844,2.321) circle (0.085);
  \node[font=\footnotesize, inner sep=1pt] at (-2.0,0.42) {$P^E_S$};
  \begin{scope}[shift={(5.75,0.3)}]
    \fill[black!12] (0,0) -- (90:1.75) arc (90:210:1.75) -- cycle;
    \foreach \t in {30,90,150} \draw[black!45, dashed, line width=0.5pt] (\t:1.9) -- (\t+180:1.9);
    \draw[->, black!40, thick] (0,0) -- (240:1.15) node[below left, inner sep=1pt, font=\footnotesize] {$-\theta$};
    \draw[->, black!40, thick] (0,0) -- (300:1.15) node[below right, inner sep=1pt, font=\footnotesize] {$-\alpha_1$};
    \draw[->, rootB, thick] (0,0) -- (0:1.15) node[right, inner sep=2pt, font=\footnotesize, rootB!75!black] {$\alpha_2$};
    \draw[->, rootC, thick] (0,0) -- (60:1.15) node[above right, inner sep=1pt, font=\footnotesize, rootC!75!black] {$\theta$};
    \draw[->, rootA, line width=1.8pt] (0,0) -- (120:1.15) node[above left, inner sep=1pt, font=\footnotesize, rootA!75!black] {$\alpha_1$};
    \draw[->, black, line width=1.8pt] (0,0) -- (180:1.15) node[left, inner sep=2pt, font=\footnotesize] {$-\alpha_2$};
    \fill (0,0) circle (1.2pt);
  \end{scope}
\end{tikzpicture}
  \caption{On the left are the lines $H_{a,1}$ for $a \in E = \{\alpha_1,\alpha_2,\theta\}$ in type $A_2$ and their $7$ regions. Each region carries one dot for each of $\alpha_1,\alpha_2,\theta$. The dashed lines are the hyperplanes $H_a$. The shaded region is $P^E_S$ for $S = \{\alpha_1\}$. On the right, for the same $S$, the roots of $G = \{\alpha_1,-\alpha_2\}$ are drawn in bold. The shaded region on the right stands for the two open chambers $wC$ with $G \subset w\Phi^+$, which are exactly the chambers that $\mathring{P}^E_S$ meets.}
  \label{fig:linialA2}
\end{figure}

\begin{example}\label{ex:A2}
Let $\Phi$ be of type $A_2$ and let $E = \Phi^+ = \{\alpha_1,\alpha_2,\theta\}$ as in \cref{ex:rootsA2}. The $3$ lines $H_{a,1}$ for $a \in E$ cut the plane into $7$ regions (\cref{fig:linialA2}, left). Of the $8$ subsets of $E$ only $\{\alpha_1,\alpha_2\}$ is not semiacyclic, because of the relation $\alpha_1 + \alpha_2 = \theta + 0$. The other $7$ subsets are exactly the labels of the regions.

Now let $S=\{\alpha_1\}$. Then
\begin{align*}
  E\setminus S &= \{\alpha_2,\theta\}, &
  (E \cup \{0\}) \setminus S &= \{\alpha_2,\theta,0\}, \\
  G   &= \{\alpha_1 - 0,\ \alpha_1-\theta\}=\{\alpha_1,-\alpha_2\}.
\end{align*}
Here $\alpha_1-\alpha_2$ is not a root, so it does not contribute to $G$.
The polyhedron and its interior are
\begin{align*}
  P^E_S &= \{x\in V : (\alpha_1,x)\geq 1,\ (\alpha_2,x)\leq 1,\ (\theta,x)\leq 1\},\\
  \mathring{P}^E_S &= \{x\in V : (\alpha_1,x)> 1,\ (\alpha_2,x)< 1,\ (\theta,x)< 1\}.
\end{align*}
For $x\in \mathring{P}^E_S$ we have $(\alpha_1,x)>1>0$ and
$(-\alpha_2,x)=(\alpha_1,x)-(\theta,x)>0$, so both roots of $G$ are positive on $\mathring{P}^E_S$.
Exactly two of the six positive systems contain $G$, namely
$\{\alpha_1,-\alpha_2,\theta\}$ and $\{\alpha_1,-\alpha_2,-\theta\}$, and $\mathring{P}^E_S$ meets
exactly the two corresponding open chambers (\cref{fig:linialA2}, right).
\end{example}

\begin{figure}[ht]
  \centering
\begin{tikzpicture}[scale=1.0, >=stealth, line cap=round, line join=round]
  \definecolor{rootA}{RGB}{0,114,178}
  \definecolor{rootB}{RGB}{213,94,0}
  \definecolor{rootC}{RGB}{0,158,115}
  \definecolor{rootD}{RGB}{204,121,167}
  \begin{scope}
    \clip (-1.700,-1.700) rectangle (3.900,3.200);
    \draw[rootA, very thick] (-7.985,-8.985) -- (8.985,7.985);
    \draw[rootB, very thick] (12.000,1.000) -- (-12.000,1.000);
    \draw[rootC, very thick] (1.000,-12.000) -- (1.000,12.000);
    \draw[rootD, very thick] (8.985,-7.985) -- (-7.985,8.985);
  \end{scope}
  \node[rootA!75!black, font=\footnotesize, right, inner sep=3pt] at (3.900,2.900) {$(e_1-e_2,x)=1$};
  \node[rootB!75!black, font=\footnotesize, left, inner sep=3pt] at (-1.700,1.000) {$(e_2,x)=1$};
  \node[rootC!75!black, font=\footnotesize, above, inner sep=3pt] at (1.000,3.200) {$(e_1,x)=1$};
  \node[rootD!75!black, font=\footnotesize, left, inner sep=3pt] at (-1.700,2.700) {$(e_1+e_2,x)=1$};
  \fill (0,0) circle (1.3pt) node[below left, inner sep=1.5pt, font=\scriptsize] {$0$};
  \draw[rootA, line width=0.5pt, fill=white] (-1.310,-0.800) circle (0.085);
  \draw[rootB, line width=0.5pt, fill=white] (-1.070,-0.800) circle (0.085);
  \draw[rootC, line width=0.5pt, fill=white] (-0.830,-0.800) circle (0.085);
  \draw[rootD, line width=0.5pt, fill=white] (-0.590,-0.800) circle (0.085);
  \fill[rootA] (0.073,-1.133) circle (0.085);
  \draw[rootB, line width=0.5pt, fill=white] (0.313,-1.133) circle (0.085);
  \draw[rootC, line width=0.5pt, fill=white] (0.553,-1.133) circle (0.085);
  \draw[rootD, line width=0.5pt, fill=white] (0.793,-1.133) circle (0.085);
  \draw[rootA, line width=0.5pt, fill=white] (-1.493,1.567) circle (0.085);
  \fill[rootB] (-1.253,1.567) circle (0.085);
  \draw[rootC, line width=0.5pt, fill=white] (-1.013,1.567) circle (0.085);
  \draw[rootD, line width=0.5pt, fill=white] (-0.773,1.567) circle (0.085);
  \draw[rootA, line width=0.5pt, fill=white] (0.442,0.667) circle (0.052);
  \draw[rootB, line width=0.5pt, fill=white] (0.592,0.667) circle (0.052);
  \draw[rootC, line width=0.5pt, fill=white] (0.742,0.667) circle (0.052);
  \fill[rootD] (0.892,0.667) circle (0.052);
  \fill[rootA] (1.207,-1.133) circle (0.085);
  \draw[rootB, line width=0.5pt, fill=white] (1.447,-1.133) circle (0.085);
  \fill[rootC] (1.687,-1.133) circle (0.085);
  \draw[rootD, line width=0.5pt, fill=white] (1.927,-1.133) circle (0.085);
  \draw[rootA, line width=0.5pt, fill=white] (-0.458,2.271) circle (0.085);
  \fill[rootB] (-0.218,2.271) circle (0.085);
  \draw[rootC, line width=0.5pt, fill=white] (0.022,2.271) circle (0.085);
  \fill[rootD] (0.262,2.271) circle (0.085);
  \draw[rootA, line width=0.5pt, fill=white] (1.108,0.667) circle (0.052);
  \draw[rootB, line width=0.5pt, fill=white] (1.258,0.667) circle (0.052);
  \fill[rootC] (1.408,0.667) circle (0.052);
  \fill[rootD] (1.558,0.667) circle (0.052);
  \fill[rootA] (2.402,-0.244) circle (0.085);
  \draw[rootB, line width=0.5pt, fill=white] (2.642,-0.244) circle (0.085);
  \fill[rootC] (2.882,-0.244) circle (0.085);
  \fill[rootD] (3.122,-0.244) circle (0.085);
  \draw[rootA, line width=0.5pt, fill=white] (1.768,2.284) circle (0.085);
  \fill[rootB] (2.008,2.284) circle (0.085);
  \fill[rootC] (2.248,2.284) circle (0.085);
  \fill[rootD] (2.488,2.284) circle (0.085);
  \fill[rootA] (2.907,1.633) circle (0.085);
  \fill[rootB] (3.147,1.633) circle (0.085);
  \fill[rootC] (3.387,1.633) circle (0.085);
  \fill[rootD] (3.627,1.633) circle (0.085);
  \draw[->, rootA, thick] (5.450,-0.200) -- (6.200,-0.950) node[below right, font=\footnotesize, inner sep=1.5pt, rootA!75!black] {$e_1-e_2$};
  \draw[->, rootB, thick] (5.450,-0.200) -- (5.450,0.550) node[above, font=\footnotesize, inner sep=1.5pt, rootB!75!black] {$e_2$};
  \draw[->, rootC, thick] (5.450,-0.200) -- (6.200,-0.200) node[right, font=\footnotesize, inner sep=1.5pt, rootC!75!black] {$e_1$};
  \draw[->, rootD, thick] (5.450,-0.200) -- (6.200,0.550) node[above right, font=\footnotesize, inner sep=1.5pt, rootD!75!black] {$e_1+e_2$};
  \fill (5.450,-0.200) circle (1.1pt);
\end{tikzpicture}
  \caption{The lines $H_{a,1}$ for $a \in E = \{e_1-e_2, e_2, e_1, e_1+e_2\}$ in type $B_2$ and their $10$ regions. Each region carries one dot for each of $e_1-e_2, e_2, e_1, e_1+e_2$.}
  \label{fig:linialB2}
\end{figure}
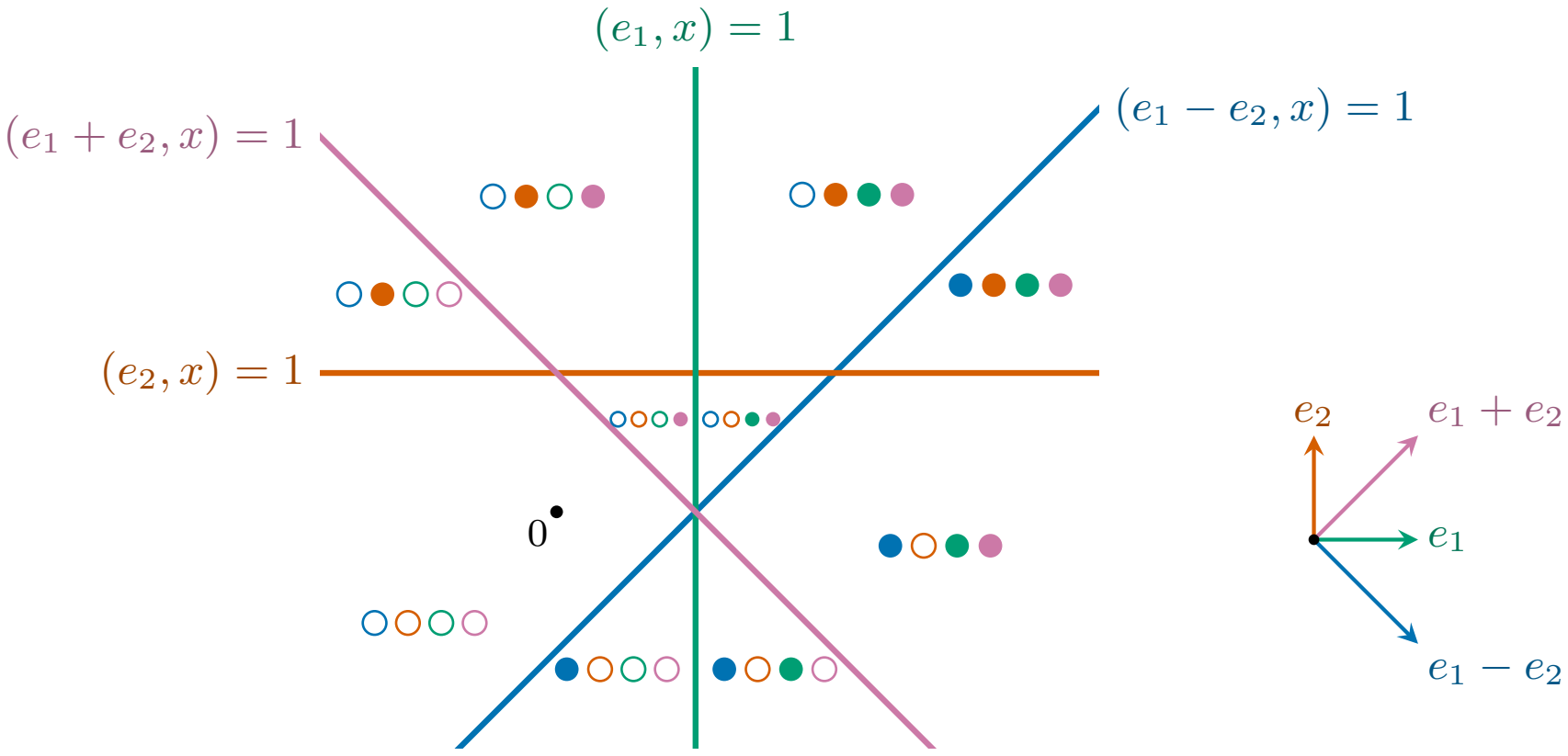

\begin{example}
\label{ex:B2all}
Let $\Phi$ be of type $B_2$ with $E = \Phi^+ = \{e_1-e_2,\ e_2,\ e_1,\ e_1+e_2\}$. The $4$ lines $H_{a,1}$ for $a \in E$ cut the plane into $10$ regions (\cref{fig:linialB2}). Hence $6$ of the $16$ subsets of $E$ are not semiacyclic:
\begin{itemize}
    \item $\{e_1\}$, because of $e_1 + e_1 = (e_1-e_2) + (e_1+e_2)$,
    \item $\{e_1-e_2,\ e_1+e_2\}$, because of $(e_1-e_2) + (e_1+e_2) = e_1 + e_1$,
    \item $\{e_1-e_2,\ e_2\}$ and $\{e_1-e_2,\ e_2,\ e_1+e_2\}$, because of $(e_1-e_2) + e_2 = e_1 + 0$,
    \item $\{e_2,\ e_1\}$ and $\{e_1-e_2,\ e_2,\ e_1\}$, because of $e_2 + e_1 = (e_1+e_2) + 0$.
\end{itemize}
\end{example}

\subsection{The main result}
\label{subsec:main}

\begin{lemma}
\label{lem:sides}
Let $E$ be parabolic and $S \subseteq E$. Let $a,b \in E$ such that $a+b = c \in \Phi$. Then we have
\begin{enumerate}
    \item if $c \in G$, then $a$ or $b$ is in $G$,
    \item if $-c \in G$, then $-a$ or $-b$ is in $G$,
    \item if $G \cap (-G) = \emptyset$ and $g,g' \in G$ with $(g,y_E) \geq 0 \geq (g',y_E)$ and $g+g' \in \Phi$, then we have $g +g' \in G$.
\end{enumerate}
\end{lemma}
\begin{proof}
Let $p,q \in E \cup \{0\}$ be distinct with $q = p+a+b$. Then $p+a$ or $p+b$ is in $E \cup \{0\}$. If $p = 0$, then $p+a = a \in E$. If $q = 0$, then $p+a = -b$ is a root with $(-b,y_E) = (p,y_E)+(a,y_E) \geq 0$, so it is in $E$. Otherwise $p$ and $q$ are roots with $p \neq q$. From \cref{lem:L21} applied to $p,a,b$, we get that $p+a$ or $p+b$ is in $\Phi \cup \{0\}$. Its pairing with $y_E$ is nonnegative, so it is in $E \cup \{0\}$.

For the first claim, we write $c = s-t$ with $s \in S$ and $t \in (E \cup \{0\}) \setminus S$. This gives us $s = t+a+b$. From the above with $p = t$ and $q = s$, without loss of generality we have $t+a \in E \cup \{0\}$. If $t+a \in S$, then $a = (t+a)-t \in G$. Otherwise $b = s-(t+a) \in G$.

For the second claim, we write $-c = s-t$ with $s \in S$ and $t \in (E \cup \{0\}) \setminus S$. This gives us $t = s+a+b$. From the above with $p = s$ and $q = t$, without loss of generality we have $s+a \in E \cup \{0\}$. If $s+a \in S$, then $-b = (s+a)-t \in G$. Otherwise $-a = s-(s+a) \in G$.

For the last claim, note that $g$ and $-g'$ are in $E$. If $(g+g',y_E) \geq 0$, then $g+g'$ is in $E$ as well. The first claim for $g+g'$ and $-g'$, whose sum is $g \in G$, tells us that $g+g'$ or $-g'$ is in $G$. Otherwise $-(g+g')$ is in $E$. The second claim for $-(g+g')$ and $g$, whose sum is $-g'$, tells us that $g+g'$ or $-g$ is in $G$. Since $G \cap (-G)$ is empty, neither $-g'$ nor $-g$ is in $G$, so we can conclude that $g+g'$ is in $G$.
\end{proof}

Recall the order $\leq$ and the upper order ideals of $\Phi^+$ from \cref{subsec:positive}.

\begin{lemma}
\label{lem:ZS}
Let $E$ be parabolic and $S \subseteq E$. Let $w \in W$ be such that $G \subseteq w\Phi^+$, and let $I$ be the upper order ideal generated by $w^{-1}(S)$. Then $I$ is an ideal of $\Phi^+$ and $w(I) \cap E = S$.
\end{lemma}
\begin{proof}
By \cref{rem:W}, replacing $E$ and $S$ by $w^{-1}(E)$ and $w^{-1}(S)$, we may assume that $w$ is the identity.

Since $S \subseteq G \subseteq \Phi^+$, the set $I$ is defined and contains $S$. If $c \in I$, say $s \leq c$ with $s \in S$, and $d \in \Phi^+$ with $c+d \in \Phi$, then we have $c+d \in \Phi^+$ and $s \leq c+d$, so $c+d \in I$. Hence $I$ is an ideal of $\Phi^+$.

It remains to show that $I \cap E \subseteq S$. Assume for the sake of contradiction that we have some $s \in S$ and $t \in E \setminus S$ with $s \leq t$. We can write $t-s = a_1 + \dots + a_k$ with $a_i \in \Phi^+$. Take the pair $s,t$ and the expression such that $k$ is minimal among all such pairs and expressions. We have $k \geq 1$ since $s \neq t$. If $k=1$, then $t-s \in \Phi^+$ and $s-t \in G \subseteq \Phi^+$, which gives a contradiction. Hence $k \geq 2$. For each $i \geq 2$ we have $a_1 + a_i \not \in \Phi \cup \{0\}$. To see this, first we have $a_1 + a_i \neq 0$ since it is a sum of positive roots. If $a_1 + a_i$ is a root, then it is positive, and we get a contradiction due to the minimality of $k$ when it was chosen.

Applying \cref{lem:L21} to $t = a_1 + s + a_2 + \dots + a_k$, we have $a_1 = t$ or $a_1 + s \in \Phi \cup \{0\}$. Since $s + a_2 + \dots + a_k$ and $a_1 + s$ are nonempty sums of positive roots, they are nonzero. From this we get that $a_1+s$ is a root. Similarly we apply \cref{lem:L21} to $s = -a_1 + t - a_2 - \dots - a_k$. We have $-a_1 \neq s$ since $s$ is positive, and $-a_1 - a_i \notin \Phi \cup \{0\}$ for $i \geq 2$ as above. Hence $t - a_1 \in \Phi \cup \{0\}$. If $t = a_1$, then $s + a_2 + \dots + a_k = 0$, which is impossible. Hence $t-a_1$ is a root as well.

Notice that we have $(a_1+s) + (t-a_1) = s+t$ and $(s+t,y_E) \geq 0$. Hence at least one of $a_1+s$ and $t-a_1$ is in $E$. Assume first that it is $a_1+s$. If $a_1+s \in S$, we take the pair $a_1+s$ and $t$, whose difference $a_2 + \dots + a_k$ has $k-1$ summands. If $a_1 + s \in E \setminus S$, we take the pair $s$ and $a_1+s$, whose difference is $a_1$. The case $t-a_1 \in E$ is similar, with the pair $s$ and $t-a_1$ if $t-a_1 \in E \setminus S$, and the pair $t-a_1$ and $t$ if $t-a_1 \in S$. In each case the difference has strictly fewer than $k$ summands, giving us a contradiction.
\end{proof}

\begin{lemma}[{cf. \cite[Proposition~3.5]{Athanasiadis05}}]
\label{lem:FD}
Let $I$ be an ideal of $\Phi^+$. Then we can find some $x \in V$ such that $(c,x) > 0$ on $\Phi^+$, $(c,x) > 1$ on $I$ and $(c,x) < 1$ on $\Phi^+ \setminus I$.
\end{lemma}
\begin{proof}
Assume first that $\Phi$ is irreducible. Applied to a single ideal, \cite[Proposition~3.5]{Athanasiadis05} gives some $x$ with $(c,x) > 1$ for $c \in I$ and $0 < (c,x) < 1$ for $c \in \Phi^+ \setminus I$, which has the three properties.

In general $\Phi$ is a disjoint union of irreducible root systems $\Phi_1,\dots,\Phi_n$ that are pairwise orthogonal. Each $\Delta \cap \Phi_i$ is a simple system of $\Phi_i$ with positive roots $\Phi^+ \cap \Phi_i$, and $I \cap \Phi_i$ is an ideal of $\Phi^+ \cap \Phi_i$. Take $x_i$ in the span of $\Phi_i$ as above and set $x = x_1 + \dots + x_n$. For $c \in \Phi_i$ we have $(c,x) = (c,x_i)$, so $x$ has the three properties.
\end{proof}

Alternatively, for $\Phi$ irreducible the point $x$ of \cref{lem:FD} can be obtained from the work of Cellini and Papi \cite[Theorem~2.6]{Cellini-Papi00}.

\begin{theorem}
\label{thm:mainA}
Let $E$ be parabolic and $S \subseteq E$. Then the following are equivalent:
\begin{enumerate}
    \item the alcoved polyhedron $P^E_S$ is full dimensional,
    \item $S$ is semiacyclic in $E$,
    \item $G \cap (-G)$ is empty,
    \item $G$ is contained in some positive system,
    \item $S = w(I) \cap E$ for some $w \in W$ and some ideal $I$ of $\Phi^+$.
\end{enumerate}
\end{theorem}
\begin{proof}
We first show that (1) implies (2). Take any $x \in \mathring{P}^E_S$. Assume for the sake of contradiction that we have $a+b=c+d$ with $a,b \in S$ and $c,d \in (E \cup \{0\}) \setminus S$. Then since $(a,x),(b,x)>1$ and $(c,x),(d,x)<1$ we have $(a+b,x) > 2 > (c+d,x)$, a contradiction.

Next we show (2) implies (3). Assume for the sake of contradiction that we have $g,-g \in G$. We can write $g = s-t$ and $-g = s'-t'$ where $s,s' \in S$ and $t,t' \in (E \cup \{0\}) \setminus S$. Then from $g+(-g) = 0$ we get $s+s' = t+t'$. This contradicts $S$ being semiacyclic.

Our next step is to show that (3) implies (4). Let $G \cap (-G)$ be empty. We first claim that for any nonempty family $F$ of elements of $G$, repetitions allowed, the sum of its members is nonzero. Assume for the sake of contradiction that such a family $F$ with sum zero exists, and take $F$ to be of the smallest cardinality among such families. We claim that there are two members $f, f'$ of $F$ such that $(f,f')<0$ and $(f,y_E)\geq 0 \geq (f',y_E)$. Summing over all $f \in F$ gives $\sum (f,y_E) = 0$. If all of the summands are zero, take any member $f$ of $F$. Then $0 = \bigl(f,\sum_{g \in F} g\bigr) = (f,f) + \sum (f,f')$, where the last sum is over the other members $f'$ of $F$. Since $(f,f) > 0$, some other member $f'$ has $(f,f')<0$. Otherwise let $\sigma$ be the sum of the members $f$ with $(f,y_E) \geq 0$. Then $(\sigma,y_E)>0$, so $\sigma \neq 0$, and the remaining members sum to $-\sigma$. Hence $0 < (\sigma,\sigma) = -\sum (f,f')$, where the sum is over the members $f$ with $(f,y_E)\geq 0$ and the members $f'$ with $(f',y_E)<0$, so again some such pair has $(f,f')<0$. Since $f' \neq -f$ (otherwise it contradicts $G \cap (-G)$ being empty), from \cref{lem:F1} we have $f+f' \in \Phi$. Thanks to \cref{lem:sides}, we have $f+f' \in G$ as well. Replacing $f,f'$ in $F$ with $f+f'$ gives a smaller nonempty family with sum zero, leading us to a contradiction.

Now we apply \cref{lem:F2} to the elements of $G$ (see \cref{rem:F2roots}). By the claim there are no nonnegative integers $t_g$, not all zero, with $\sum_{g \in G} t_g g = 0$. So we can find some $x$ such that $(g,x)>0$ for all $g \in G$. Slightly perturbing the point $x$ to get $z$ with $(a,z) \neq 0$ for all $a \in \Phi$ and still $(g,z)>0$ for all $g \in G$ gives a positive system $\{a \in \Phi: (a,z)>0\}$ that contains $G$.

Next we show that (4) implies (5). Let $G$ be contained in some positive system, which is $w\Phi^+$ for some $w \in W$. Since $S \subseteq G$ we have $w^{-1}(S) \subseteq \Phi^+$ as well. Take $I$ to be the upper order ideal generated by $w^{-1}(S)$. Then by \cref{lem:ZS}, we have that $I$ is an ideal of $\Phi^+$ with $w(I) \cap E = S$ as desired.

Lastly we show that (5) implies (1) to complete the cycle. Let $S = w(I) \cap E$ for some $w \in W$ and some ideal $I$ of $\Phi^+$. By \cref{rem:W}, replacing $E$ and $S$ by $w^{-1}(E)$ and $w^{-1}(S)$, we may assume that $w$ is the identity. Take $x$ as in \cref{lem:FD}. For $a \in S$ we have $a \in I$ and hence $(a,x) > 1$. For $a \in E \setminus S$ we have $a \notin I$, so either $a \in \Phi^+ \setminus I$ or $-a \in \Phi^+$. In both cases we get $(a,x) < 1$. Hence $x \in \mathring{P}^E_S$, so the polyhedron $P^E_S$ is full dimensional.
\end{proof}

\section{Generalizing tournaments using weights}
\label{sec:tournaments}

In this section we generalize the result of Postnikov and Stanley that describes the regions of the Linial arrangement of type $A_{n-1}$ using semiacyclic tournaments \cite[Proposition~8.5 and Theorem~8.6]{Postnikov-Stanley00}. In their construction, a subset $S$ of the positive roots $e_i - e_j$ (for $i<j$) gives a tournament on $[n]$ with $i \rightarrow j$ if $e_i - e_j \in S$ and $j \rightarrow i$ otherwise. Moreover the alcoved polyhedron of $S$ is full dimensional if and only if the tournament has no ascending cycle (in other words, it is semiacyclic). We generalize this to all irreducible root systems, by replacing $[n]$ with a suitable set of weights.

Throughout this section $\Phi$ is irreducible and $E = \Phi^+$.

\subsection{The digraph of a subset}
\label{subsec:digraph}

\begin{definition}
\label{def:gamma}
Let $\Lambda$ be a subset of $V$ and $S \subseteq E$. The digraph $\Gamma_\Lambda(S)$ has vertex set $\Lambda$. For every pair $\lambda,\mu \in \Lambda$ with $\lambda - \mu \in E$ it has the arc $\lambda \rightarrow \mu$ if $\lambda - \mu \in S$, which we call an \emph{ascent}, and the arc $\mu \rightarrow \lambda$ if $\lambda - \mu \in E \setminus S$, which we call a \emph{descent}. There are no other arcs. A \emph{cycle} of $\Gamma_\Lambda(S)$ is a directed cycle on distinct vertices. It is \emph{ascending} if it has at least as many ascents as descents.
\end{definition}

A \emph{weight} is a vector $\lambda \in V$ such that $\langle \lambda,a^\vee\rangle = 2(\lambda,a)/(a,a)$ is an integer for every root $a$. A set $\Lambda$ of weights is \emph{saturated} if for every $\lambda \in \Lambda$ and every root $a$ we have $\lambda - ia \in \Lambda$ for all integers $i$ between $0$ and $\langle \lambda,a^\vee\rangle$ \cite[\S 13.4]{Humphreys72}, \cite[Ch.~VI, \S 1, Exercise~23]{Bourbaki07}.

Recall that $W$ is the Weyl group of $\Phi$. Any saturated set is stable under $W$, since $s_a(\lambda) = \lambda - \langle \lambda,a^\vee\rangle a$ \cite[\S 13.4]{Humphreys72}.

\begin{remark}
\label{rem:saturated}
There are many saturated sets. The set of all roots together with $0$ is saturated \cite[\S 13.4]{Humphreys72}. The set of short roots together with $0$ is saturated as well. The short roots form one orbit of $W$, and this orbit together with $0$ is the smallest saturated set that contains the dominant short root \cite[\S 2 and Remark~2.2]{Stembridge98}. The orbit $W\omega$ of a weight $\omega \neq 0$ is saturated if and only if $\langle \omega,a^\vee\rangle \in \{-1,0,1\}$ for every root $a$ \cite[Exercise~13.13]{Humphreys72} (see also the proof of \cite[Proposition~1.12]{Stembridge98}), as for the set $\Lambda$ of \cref{ex:typeA}. More generally, for a dominant weight $\lambda$ the dominant weights below $\lambda$ together with their conjugates under $W$ form a saturated set \cite[Theorem~1.9]{Stembridge98}, see also \cite[Exercise~13.10]{Humphreys72}.
\end{remark}

\begin{theorem}
\label{thm:W}
Let $\Lambda$ be a saturated set of weights that contains a nonzero weight, and let $S \subseteq E$. Then the following are equivalent:
\begin{enumerate}
    \item the alcoved polyhedron $P^E_S$ is full dimensional,
    \item $\Gamma_\Lambda(S)$ has no ascending cycle,
    \item $\Gamma_\Lambda(S)$ has no ascending cycle of length $3$ or $4$,
    \item $S$ is semiacyclic in $E$.
\end{enumerate}
\end{theorem}

\begin{proof}
From \cref{thm:mainA}, we have the equivalence of (1) and (4). It is clear that (2) implies (3). Hence we only need to show that (1) implies (2) and (3) implies (4) to complete the cycle.

We first show that (1) implies (2). Take an arbitrary point $x \in \mathring{P}^E_S$. For each arc $\lambda \rightarrow \mu$, an ascent gives $(\lambda-\mu,x)>1$ and a descent gives $(\lambda-\mu,x)>-1$. Over the arcs of a cycle the left-hand sides add up to zero, since every vertex of the cycle appears once as $\lambda$ and once as $\mu$. Hence the cycle has strictly more descents than ascents, so no cycle is ascending.

It now remains to show that (3) implies (4). Assume for the sake of contradiction that we have some $a+b=c+d$ where $a,b \in S$ and $c,d \in (E \cup \{0\}) \setminus S$. Since $(a,c)+(a,d)+(b,c)+(b,d) = (a+b,c+d) = (a+b,a+b)>0$, we have without loss of generality that $(a,c) >0$. In particular $c \neq 0$, and $a \neq c$ since $a \in S$ and $c \in E \setminus S$. Then from \cref{lem:F1}, we have that $r = a-c = d-b$ is a root.

Let $\lambda$ be a nonzero element of $\Lambda$. The set $\Lambda$ is stable under $W$, so it contains the orbit $W\lambda$. Since $\Phi$ is irreducible, $W$ acts irreducibly on $V$ \cite[\S 10.4, Lemma~B]{Humphreys72}. The span of $W\lambda$ is a nonzero subspace stable under $W$, so it is all of $V$. Hence some $p \in W\lambda$ has $(p,r) \neq 0$. Replacing $p$ by $s_r(p)$ if necessary, we get $p \in \Lambda$ with $(p,r) > 0$. Since $\Lambda$ is saturated, we have $q = p-r \in \Lambda$. From $(p,a) - (p,c) = (p,r) > 0$ we have $(p,a)>0$ or $(p,c)<0$, so $m = p-a$ or $m = p+c$ is in $\Lambda$. In the first case we get $p \rightarrow p-a \rightarrow q$ that has an ascent ($a$) and a descent ($c$). In the second case we get $p \rightarrow p+c \rightarrow q$ that has a descent ($c$) and an ascent ($a$). In both cases we get a directed path of length $2$ from $p$ to $q$ that has exactly one ascent and one descent.

If $d = 0$, then $q = p+b$ and $q \rightarrow p$ is an ascent, so we get a cycle of length $3$ with two ascents and one descent. If $d \neq 0$, then similarly from $(p,d)-(p,b) = (p,r)>0$ we have that $m' = p-d$ or $m' = p+b$ is in $\Lambda$, and we get a directed path $q \rightarrow m' \rightarrow p$ of length $2$ that has exactly one descent and one ascent. We have $m \neq m'$, since $a \neq d$, $c \neq b$, $a+b \neq 0$ and $c+d \neq 0$. Hence we get a cycle of length $4$ with the same number of ascents and descents. In both cases we have an ascending cycle of length $3$ or $4$, which gives us a contradiction.
\end{proof}

\begin{example}
\label{ex:typeA}
Let $\Phi$ be of type $A_{n-1}$ as in \cref{subsec:roots} and let $E = \Phi^+ = \{e_i - e_j : i<j\}$. Let $\lambda_i$ be the orthogonal projection of $e_i$ to $V$, so that $\lambda_i - \lambda_j = e_i - e_j$. Since $(\lambda_i,b) = (e_i,b)$ for every root $b$, one can think of $\lambda_i$ as $e_i$. Hence $\Lambda = \{\lambda_1,\dots,\lambda_n\}$ is saturated (\cref{rem:saturated}) and for $i<j$ we have an arc $\lambda_i \rightarrow \lambda_j$ if $e_i - e_j \in S$ and an arc $\lambda_j \rightarrow \lambda_i$ otherwise. This is the tournament of Postnikov and Stanley. In this case the equivalence of (1) and (2) in \cref{thm:W} is \cite[Proposition~8.5]{Postnikov-Stanley00}. The equivalence of (2) and (3) is \cite[Theorem~8.6]{Postnikov-Stanley00}.
\end{example}

\begin{figure}[ht]
  \centering
\begin{tikzpicture}[scale=0.95, >=stealth, line cap=round,
    v/.style={circle, draw, fill=white, inner sep=0pt, minimum size=4.6mm, font=\scriptsize},
    arc/.style={->, thick}]
  \definecolor{rootA}{RGB}{0,114,178}
  \definecolor{rootB}{RGB}{213,94,0}
  \definecolor{rootC}{RGB}{0,158,115}
  \definecolor{rootD}{RGB}{204,121,167}
  \definecolor{badtint}{RGB}{200,60,40}
  \node[v] (n00) at (0.00,0.00) {$1$};
  \node[v] (n01) at (1.00,0.00) {$2$};
  \node[v] (n02) at (2.00,0.00) {$3$};
  \draw[arc, rootA] (n01) to[bend left=42] (n00);
  \draw[arc, rootB] (n02) to[bend left=42] (n01);
  \draw[arc, rootC] (n02) to[bend left=50] (n00);
  \draw[rootA, line width=0.5pt, fill=white] (0.800,-1.250) circle (0.070);
  \draw[rootB, line width=0.5pt, fill=white] (1.000,-1.250) circle (0.070);
  \draw[rootC, line width=0.5pt, fill=white] (1.200,-1.250) circle (0.070);
  \node[v] (n10) at (3.35,0.00) {$1$};
  \node[v] (n11) at (4.35,0.00) {$2$};
  \node[v] (n12) at (5.35,0.00) {$3$};
  \draw[arc, rootA] (n10) to[bend left=42] (n11);
  \draw[arc, rootB] (n12) to[bend left=42] (n11);
  \draw[arc, rootC] (n12) to[bend left=50] (n10);
  \fill[rootA] (4.150,-1.250) circle (0.070);
  \draw[rootB, line width=0.5pt, fill=white] (4.350,-1.250) circle (0.070);
  \draw[rootC, line width=0.5pt, fill=white] (4.550,-1.250) circle (0.070);
  \node[v] (n20) at (6.70,0.00) {$1$};
  \node[v] (n21) at (7.70,0.00) {$2$};
  \node[v] (n22) at (8.70,0.00) {$3$};
  \draw[arc, rootA] (n21) to[bend left=42] (n20);
  \draw[arc, rootB] (n21) to[bend left=42] (n22);
  \draw[arc, rootC] (n22) to[bend left=50] (n20);
  \draw[rootA, line width=0.5pt, fill=white] (7.500,-1.250) circle (0.070);
  \fill[rootB] (7.700,-1.250) circle (0.070);
  \draw[rootC, line width=0.5pt, fill=white] (7.900,-1.250) circle (0.070);
  \node[v] (n30) at (10.05,0.00) {$1$};
  \node[v] (n31) at (11.05,0.00) {$2$};
  \node[v] (n32) at (12.05,0.00) {$3$};
  \draw[arc, rootA] (n31) to[bend left=42] (n30);
  \draw[arc, rootB] (n32) to[bend left=42] (n31);
  \draw[arc, rootC] (n30) to[bend left=50] (n32);
  \draw[rootA, line width=0.5pt, fill=white] (10.850,-1.250) circle (0.070);
  \draw[rootB, line width=0.5pt, fill=white] (11.050,-1.250) circle (0.070);
  \fill[rootC] (11.250,-1.250) circle (0.070);
  \node[v] (n40) at (0.00,-2.75) {$1$};
  \node[v] (n41) at (1.00,-2.75) {$2$};
  \node[v] (n42) at (2.00,-2.75) {$3$};
  \draw[arc, rootA] (n40) to[bend left=42] (n41);
  \draw[arc, rootB] (n42) to[bend left=42] (n41);
  \draw[arc, rootC] (n40) to[bend left=50] (n42);
  \fill[rootA] (0.800,-4.000) circle (0.070);
  \draw[rootB, line width=0.5pt, fill=white] (1.000,-4.000) circle (0.070);
  \fill[rootC] (1.200,-4.000) circle (0.070);
  \node[v] (n50) at (3.35,-2.75) {$1$};
  \node[v] (n51) at (4.35,-2.75) {$2$};
  \node[v] (n52) at (5.35,-2.75) {$3$};
  \draw[arc, rootA] (n51) to[bend left=42] (n50);
  \draw[arc, rootB] (n51) to[bend left=42] (n52);
  \draw[arc, rootC] (n50) to[bend left=50] (n52);
  \draw[rootA, line width=0.5pt, fill=white] (4.150,-4.000) circle (0.070);
  \fill[rootB] (4.350,-4.000) circle (0.070);
  \fill[rootC] (4.550,-4.000) circle (0.070);
  \node[v] (n60) at (6.70,-2.75) {$1$};
  \node[v] (n61) at (7.70,-2.75) {$2$};
  \node[v] (n62) at (8.70,-2.75) {$3$};
  \draw[arc, rootA] (n60) to[bend left=42] (n61);
  \draw[arc, rootB] (n61) to[bend left=42] (n62);
  \draw[arc, rootC] (n60) to[bend left=50] (n62);
  \fill[rootA] (7.500,-4.000) circle (0.070);
  \fill[rootB] (7.700,-4.000) circle (0.070);
  \fill[rootC] (7.900,-4.000) circle (0.070);
  \fill[badtint, opacity=0.10, rounded corners=3pt] (9.50,-4.30) rectangle (12.60,-1.80);
  \node[v] (n70) at (10.05,-2.75) {$1$};
  \node[v] (n71) at (11.05,-2.75) {$2$};
  \node[v] (n72) at (12.05,-2.75) {$3$};
  \draw[arc, rootA] (n70) to[bend left=42] (n71);
  \draw[arc, rootB] (n71) to[bend left=42] (n72);
  \draw[arc, rootC] (n72) to[bend left=50] (n70);
  \fill[rootA] (10.850,-4.000) circle (0.070);
  \fill[rootB] (11.050,-4.000) circle (0.070);
  \draw[rootC, line width=0.5pt, fill=white] (11.250,-4.000) circle (0.070);
\end{tikzpicture}
  \caption{The tournament $\Gamma_\Lambda(S)$ in type $A_2$ on the vertices $1,2,3$ (standing for $\lambda_1,\lambda_2,\lambda_3$) for each subset $S$ of $\{\alpha_1,\alpha_2,\theta\}$. Ascents are drawn above the line and descents below. The dots show $S$ as in \cref{fig:linialA2}. The shaded tournament is the only one with an ascending cycle.}
  \label{fig:tournA2}
\end{figure}
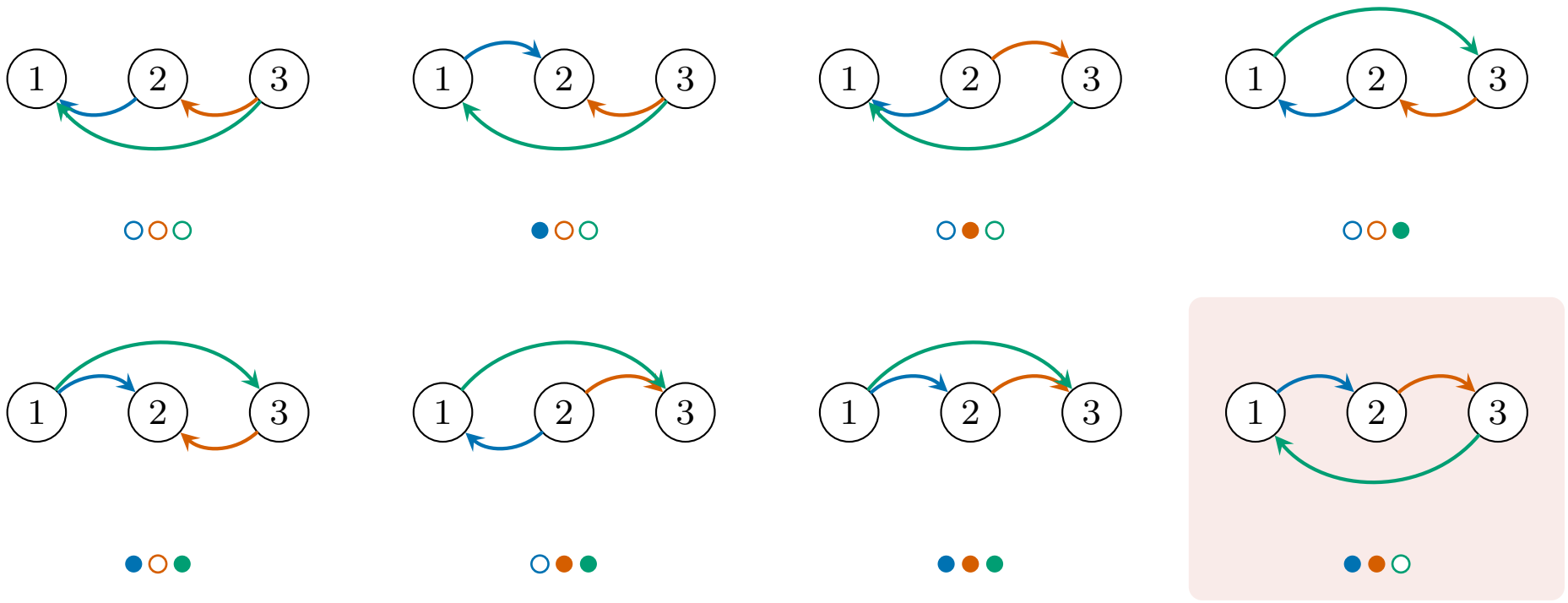

For $n = 3$ the $8$ tournaments are shown in \cref{fig:tournA2}, with $\alpha_1 = e_1 - e_2$, $\alpha_2 = e_2 - e_3$ and $\theta = e_1 - e_3$. Only the tournament of $S = \{\alpha_1,\alpha_2\}$ has an ascending cycle, namely $1 \rightarrow 2 \rightarrow 3 \rightarrow 1$ with $2$ ascents and $1$ descent, in agreement with \cref{ex:A2}.

\begin{figure}[ht]
  \centering
\begin{tikzpicture}[scale=1, >=stealth, line cap=round,
    v/.style={circle, draw, fill=white, inner sep=0pt, minimum size=7mm, font=\footnotesize},
    arc/.style={->, thick}, arcbold/.style={->, line width=1.6pt}, arcthin/.style={->, line width=0.6pt, opacity=0.55}]
  \definecolor{rootA}{RGB}{0,114,178}
  \definecolor{rootB}{RGB}{213,94,0}
  \definecolor{rootC}{RGB}{0,158,115}
  \definecolor{rootD}{RGB}{204,121,167}
  \definecolor{badtint}{RGB}{200,60,40}
  \node[v] (a0) at (0.00,0.00) {$e_1$};
  \node[v] (a1) at (1.55,0.00) {$e_2$};
  \node[v, dashed] (a2) at (3.10,0.00) {$0$};
  \node[v] (a3) at (4.65,0.00) {$-e_2$};
  \node[v] (a4) at (6.20,0.00) {$-e_1$};
  \draw[arcthin, rootA] (a1) to[bend left=42] (a0);
  \draw[arcbold, rootA] (a4) to[bend left=42] (a3);
  \draw[arcthin, rootB] (a2) to[bend left=42] (a1);
  \draw[arcthin, rootB] (a3) to[bend left=42] (a2);
  \draw[arcbold, rootC] (a0) to[bend left=50] (a2);
  \draw[arcbold, rootC] (a2) to[bend left=50] (a4);
  \draw[arcbold, rootD] (a3) to[bend left=54] (a0);
  \draw[arcthin, rootD] (a4) to[bend left=54] (a1);
  \draw[rootA, line width=0.5pt, fill=white] (-1.780,0.000) circle (0.075);
  \draw[rootB, line width=0.5pt, fill=white] (-1.560,0.000) circle (0.075);
  \fill[rootC] (-1.340,0.000) circle (0.075);
  \draw[rootD, line width=0.5pt, fill=white] (-1.120,0.000) circle (0.075);
  \node[font=\footnotesize, anchor=west] at (6.90,0.00) {$S=\{e_1\}$};
  \node[v] (c0) at (0.00,-3.30) {$e_1$};
  \node[v] (c1) at (1.55,-3.30) {$e_2$};
  \node[v, dashed] (c2) at (3.10,-3.30) {$0$};
  \node[v] (c3) at (4.65,-3.30) {$-e_2$};
  \node[v] (c4) at (6.20,-3.30) {$-e_1$};
  \draw[arc, rootA] (c1) to[bend left=42] (c0);
  \draw[arc, rootA] (c4) to[bend left=42] (c3);
  \draw[arc, rootB] (c1) to[bend left=42] (c2);
  \draw[arc, rootB] (c2) to[bend left=42] (c3);
  \draw[arc, rootC] (c2) to[bend left=50] (c0);
  \draw[arc, rootC] (c4) to[bend left=50] (c2);
  \draw[arc, rootD] (c3) to[bend left=54] (c0);
  \draw[arc, rootD] (c4) to[bend left=54] (c1);
  \draw[rootA, line width=0.5pt, fill=white] (-1.780,-3.300) circle (0.075);
  \fill[rootB] (-1.560,-3.300) circle (0.075);
  \draw[rootC, line width=0.5pt, fill=white] (-1.340,-3.300) circle (0.075);
  \draw[rootD, line width=0.5pt, fill=white] (-1.120,-3.300) circle (0.075);
  \node[font=\footnotesize, anchor=west] at (6.90,-3.30) {$S=\{e_2\}$};
  \node[v] (b0) at (0.00,-7.00) {$e_1$};
  \node[v] (b1) at (1.55,-7.00) {$e_2$};
  \node[v, dashed] (b2) at (3.10,-7.00) {$0$};
  \node[v] (b3) at (4.65,-7.00) {$-e_2$};
  \node[v] (b4) at (6.20,-7.00) {$-e_1$};
  \draw[arc, rootA] (b1) to[bend left=42] (b0);
  \draw[arc, rootA] (b4) to[bend left=42] (b3);
  \draw[arc, rootB] (b2) to[bend left=42] (b1);
  \draw[arc, rootB] (b3) to[bend left=42] (b2);
  \draw[arc, rootC] (b0) to[bend left=50] (b2);
  \draw[arc, rootC] (b2) to[bend left=50] (b4);
  \draw[arc, rootD] (b0) to[bend left=54] (b3);
  \draw[arc, rootD] (b1) to[bend left=54] (b4);
  \draw[rootA, line width=0.5pt, fill=white] (-1.780,-7.000) circle (0.075);
  \draw[rootB, line width=0.5pt, fill=white] (-1.560,-7.000) circle (0.075);
  \fill[rootC] (-1.340,-7.000) circle (0.075);
  \fill[rootD] (-1.120,-7.000) circle (0.075);
  \node[font=\footnotesize, anchor=west] at (6.90,-7.00) {$S=\{e_1,\,e_1+e_2\}$};
\end{tikzpicture}
\caption{The digraph $\Gamma_\Lambda(S)$ in type $B_2$ for three sets $S$, with $\Lambda = \{e_1, e_2, 0, -e_2, -e_1\}$. Ascents are drawn above the line and descents below, and each arc has the colour of its root in \cref{fig:linialB2}. On the top is $S = \{e_1\}$, with an ascending cycle of length $4$ in bold. In the middle is $S = \{e_2\}$, with no cycle. On the bottom is $S = \{e_1, e_1+e_2\}$, with no ascending cycle.}
  \label{fig:gammaB2}
\end{figure}
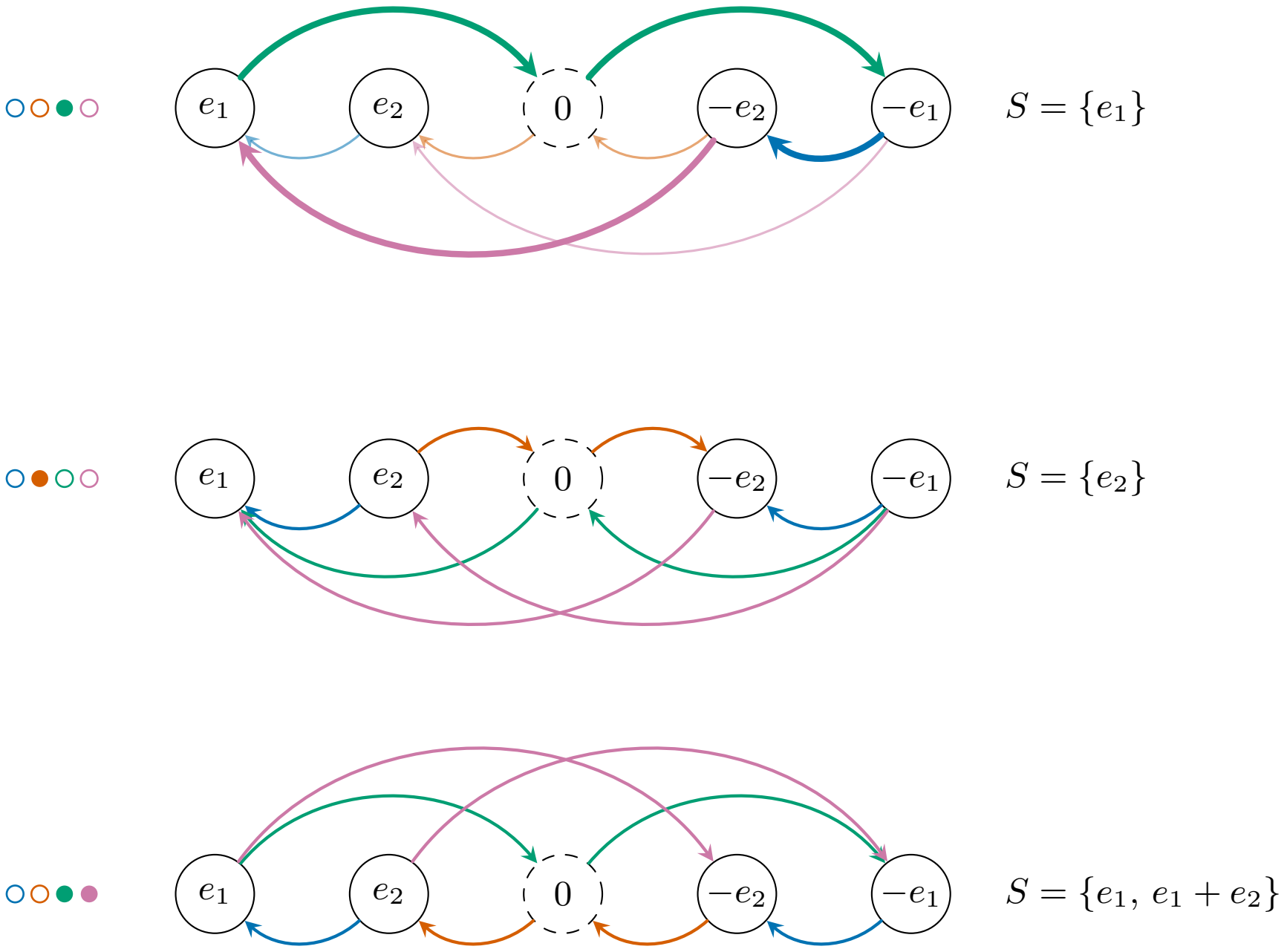

\begin{example}
\label{ex:B2graph}
Let $\Phi$ and $E$ be as in \cref{ex:B2all} (type $B_2$). The short roots are $\pm e_1$ and $\pm e_2$, so $\Lambda = \{e_1,\ e_2,\ 0,\ -e_2,\ -e_1\}$ is saturated (\cref{rem:saturated}). Each root of $E$ is a difference of two points of $\Lambda$ in two ways, for instance $e_1 = e_1 - 0 = 0 - (-e_1)$, so it gives two arcs. There is no arc between $e_i$ and $-e_i$, since $2e_i$ is not a root, so $\Gamma_\Lambda(S)$ is not a tournament. For $S = \{e_1\}$ the cycle
\[
  e_1 \rightarrow 0 \rightarrow -e_1 \rightarrow -e_2 \rightarrow e_1
\]
has two ascents and two descents, so it is ascending (\cref{fig:gammaB2}, top). It gives the relation $e_1 + e_1 = (e_1-e_2) + (e_1+e_2)$, the first relation of \cref{ex:B2all}. For $S = \{e_1,\ e_1+e_2\}$, which labels a region in \cref{fig:linialB2}, there is no ascending cycle (\cref{fig:gammaB2}, bottom).
\end{example}

\subsection{Bounded regions}
\label{subsec:bounded}

Hetyei showed that the bounded regions of the Linial arrangement correspond to the strongly connected semiacyclic tournaments \cite[Corollary~3.12]{Hetyei25}. Ehrenborg defined the level of a set as the smallest dimension of a subspace such that the set stays within bounded distance of it \cite[Definition~1.2]{Ehrenborg19}. For a region this is the dimension of its recession cone \cite[\S 1]{Chen-Fu-Wang-Yang26}. In type $A$ the level of a region in $\mathbb{R}^n$ is the number of strong components of its digraph \cite[Theorem~2.7]{Chen-Fu-Wang-Yang26}, see also \cite[Proposition~9 and Lemma~15]{Joswig-Loho16}. In this subsection we extend these results to all irreducible root systems.

Let $S \subseteq E$. Note that $\lambda \rightarrow \mu$ is an arc of $\Gamma_\Lambda(S)$ if and only if $\lambda - \mu \in S \cup -(E \setminus S)$. We set
\[
  \Rec^E_S := \{x \in V : (a,x) \geq 0 \text{ for all } a \in S \cup -(E \setminus S)\}.
\]
When $P^E_S$ is nonempty, $\Rec^E_S$ is its recession cone \cite[\S 8.2, (4)]{Schrijver86}.

Although the sets $\Lambda$ in our examples are finite, we state the following result for any saturated set $\Lambda$.

\begin{proposition}
\label{prop:cone}
Let $\Lambda$ be a saturated set of weights that contains a nonzero weight, and let $S \subseteq E$. For $a \in S \cup -(E \setminus S)$ the following are equivalent:
\begin{enumerate}
    \item $(a,x) = 0$ for all $x \in \Rec^E_S$,
    \item every arc $\lambda \rightarrow \mu$ of $\Gamma_\Lambda(S)$ with $\lambda - \mu = a$ lies on a cycle,
    \item some arc $\lambda \rightarrow \mu$ of $\Gamma_\Lambda(S)$ with $\lambda - \mu = a$ lies on a cycle.
\end{enumerate}
In particular, if $Z$ denotes the span of the differences $\lambda - \mu$ over all arcs $\lambda \rightarrow \mu$ that lie on a cycle, then $\dim \Rec^E_S = \dim V - \dim Z$.
\end{proposition}

\begin{proof}
We start by showing that (1) implies (2). Assume for the sake of contradiction that there is some arc $\lambda \rightarrow \mu$ with $\lambda - \mu = a$ that does not lie on any cycle. Let $\Lambda'$ be the set of $\nu \in \Lambda$ with $(\nu,\nu) \leq \max((\lambda,\lambda),(\mu,\mu))$. It is finite and saturated. The digraph $\Gamma_{\Lambda'}(S)$ is an induced subgraph of $\Gamma_\Lambda(S)$, so the arc $\lambda \rightarrow \mu$ does not lie on any cycle of $\Gamma_{\Lambda'}(S)$ either.

Let $U$ denote the set of vertices of $\Gamma_{\Lambda'}(S)$ reachable from $\mu$, and let $-z$ denote the sum of the elements of $U$. No arc leaves $U$. We have $\mu \in U$ and $\lambda \notin U$, since otherwise a shortest directed path from $\mu$ to $\lambda$ together with the arc $\lambda \rightarrow \mu$ would form a cycle.

We claim that $z \in \Rec^E_S$. Fix $b \in S \cup -(E \setminus S)$. The set $\Lambda'$ is a disjoint union of strings $\nu, \nu - b, \dots, \nu - mb$, each of which is inclusion-wise maximal among such strings. We have $\langle \nu,b^\vee\rangle \geq 0$, since otherwise $\nu + b \in \Lambda'$ by saturation, which contradicts the maximality of the string. By saturation again, the points from $\nu$ to $s_b(\nu) = \nu - \langle \nu,b^\vee\rangle b$ are in $\Lambda'$, so they belong to the string. Since $\Lambda'$ is stable under $s_b$, the reflection $s_b$ maps the string to a maximal string that contains $s_b(\nu)$, which is the string itself. Hence $s_b$ reverses the string ($s_b(\nu) = \nu - mb$ and $m = \langle \nu,b^\vee\rangle$). From this we get that the values of $(\cdot,b)$ along the string are $(m/2 - i)(b,b)$ for $i = 0,\dots,m$. By the choice of $b$, each step $\nu - ib \rightarrow \nu - (i+1)b$ is an arc. Since no arc leaves $U$, if $U$ contains a point $\nu - ib$ of the string then it contains the entire postfix $\nu - ib, \dots, \nu - mb$ of the string. The sum of $(\cdot,b)$ over the points of the string in $U$ is at most $0$, and it is strictly negative unless $U$ contains the whole string or none. Summing over all strings we get $(b,z) \geq 0$ and hence $z \in \Rec^E_S$ as desired.

Now take $b = a$. The string through $\mu$ contains $\lambda = \mu + a$, and $U$ contains $\mu$ but not $\lambda$. Hence we get $(a,z) > 0$, which contradicts (1).

It is clear that (2) implies (3), once we know that there is some arc $\lambda \rightarrow \mu$ with $\lambda - \mu = a$. As in the proof of \cref{thm:W}, we can find some $p \in \Lambda$ with $(p,a) > 0$, and then $p \rightarrow p-a$ is such an arc since $\Lambda$ is saturated.

All that remains is to show that (3) implies (1). Let $\lambda \rightarrow \mu$ be an arc with $\lambda - \mu = a$ that lies on a cycle, and let $x \in \Rec^E_S$. As in the proof of \cref{thm:W}, summing $(\lambda' - \mu',x)$ over the arcs $\lambda' \rightarrow \mu'$ of the cycle gives zero. Each summand is nonnegative since $\lambda' - \mu' \in S \cup -(E \setminus S)$. Hence all of them are zero, and in particular $(a,x) = 0$.

For the last claim, let $B$ be the set of $a \in S \cup -(E \setminus S)$ that satisfy (1), and let $B' = (S \cup -(E \setminus S)) \setminus B$. By the equivalence we get that $Z$ is the span of $B$. We have $\Rec^E_S \subseteq B^\perp$. For each $a \in B'$ pick some $x_a \in \Rec^E_S$ with $(a,x_a) > 0$, and let $x^*$ be the sum of these points. Then $(a,x^*) > 0$ for all $a \in B'$, so $x^* + v \in \Rec^E_S$ for every sufficiently small $v \in B^\perp$. Hence $\dim \Rec^E_S = \dim B^\perp = \dim V - \dim Z$.
\end{proof}

From \cref{prop:cone} we can get a result that generalizes the result of Hetyei \cite[Corollary~3.12]{Hetyei25} to all irreducible types.

\begin{corollary}
\label{cor:bounded}
Let $\Lambda$ be a saturated set of weights that contains a nonzero weight, and let $S$ be semiacyclic in $E$. Then the polyhedron $P^E_S$ is bounded if and only if every connected component of $\Gamma_\Lambda(S)$ is strongly connected.
\end{corollary}
\begin{proof}
From \cref{thm:mainA}, the polyhedron $P^E_S$ is nonempty, so its recession cone is $\Rec^E_S$. It is bounded if and only if $\Rec^E_S = \{0\}$ \cite[\S 8.2, (5)(iii)]{Schrijver86}. Since $S \cup -(E \setminus S)$ spans $V$, this happens if and only if $(a,x) = 0$ for all $a \in S \cup -(E \setminus S)$ and $x \in \Rec^E_S$, which holds if and only if every arc is on a cycle by \cref{prop:cone}. Every arc is on a cycle if and only if every connected component is strongly connected.
\end{proof}

\begin{example}
\label{ex:boundedB2}
Let $\Phi$, $E$ and $\Lambda$ be as in \cref{ex:B2graph} (type $B_2$). For $S = \{e_1,\ e_1+e_2\}$ the digraph $\Gamma_\Lambda(S)$ has the cycles $e_1 \rightarrow 0 \rightarrow e_2 \rightarrow e_1$ and $0 \rightarrow -e_1 \rightarrow -e_2 \rightarrow 0$ (\cref{fig:gammaB2}, bottom). Hence it is strongly connected, and the region is a bounded triangle in \cref{fig:linialB2}. For $S = \{e_2\}$ every arc goes forward in the order $-e_1,\ e_2,\ 0,\ -e_2,\ e_1$ (\cref{fig:gammaB2}, middle). Hence the digraph is acyclic, so $Z = 0$ and the recession cone of the region is full dimensional.
\end{example}

\section{Threshold sets of roots}
\label{sec:threshold}

A \emph{threshold gate} (or linear threshold gate) is a logic gate that computes a weighted sum of its binary inputs. It outputs $1$ if the sum meets a threshold $\tau$ and $0$ otherwise. A Boolean function $f \colon \{0,1\}^n \to \{0,1\}$ with true set $f^{-1}(1)$ and false set $f^{-1}(0)$ is a \emph{threshold function} if there exist real weights $w_1,\dots,w_n$ and a threshold $\tau$ such that $\sum_{i=1}^n w_ix_i \geq \tau$ if and only if $x$ is in the true set (cf. \cite[Definition~3]{Lozin-Razgon-Zamaraev-Zamaraeva-Zolotykh17}). Geometrically, the true set and the false set are separated by a hyperplane in $\mathbb{R}^n$. Threshold functions can be characterized by a combinatorial condition, without solving systems of linear inequalities. For $k \geq 2$, a function is \emph{$k$-asummable} if for any $2 \leq m \leq k$, no sum of $m$ vectors from the true set equals a sum of $m$ vectors from the false set, where repetitions of vectors are allowed. By a theorem of Chow and Elgot, a Boolean function is a threshold function if and only if it is $k$-asummable for all $k \geq 2$ \cite{Chow61,Elgot61}, see \cite[Theorem~4]{Lozin-Razgon-Zamaraev-Zamaraeva-Zolotykh17} and \cite[Theorem~2.3]{Chiarelli-Milanic19}.

We will use this model to study sets of roots instead of the cube. Let $E$ be any subset of $\Phi$ and let $S \subseteq E$. We take the points $E \cup \{0\}$ of $V$, with $S$ as the set of true points and $(E \cup \{0\}) \setminus S$ as the set of false points. We say that $S$ is a \emph{threshold set} of $E$ if there is some $x \in V$ such that $(a,x) > 1$ for all $a \in S$ and $(a,x) < 1$ for all $a \in E \setminus S$. In other words, the hyperplane $(\cdot,x) = 1$ separates $S$ from $(E \cup \{0\}) \setminus S$. Recall from \cref{def:semiacyclic} that $S$ is semiacyclic in $E$ if there are no $a,b \in S$ and $c,d \in (E \cup \{0\}) \setminus S$ with $a+b = c+d$. This says exactly that the function on $E \cup \{0\}$ that is $1$ on $S$ and $0$ elsewhere is $2$-asummable. Every threshold set of $E$ is semiacyclic in $E$, since such a relation would give $(a+b,x) > 2 > (c+d,x)$.

\begin{theorem}
\label{thm:slice}
Let $E$ be a parabolic subset of $\Phi$, let $p \in V$ and let $k \geq 0$ be a real number, and let $X = \{a \in E : (a,p) = k\}$. Then the threshold sets of $X$ are exactly the semiacyclic subsets of $X$ (in other words, the $2$-asummable ones).
\end{theorem}
\begin{proof}
Every threshold set of $X$ is semiacyclic in $X$, so we only need to show the converse.

Let $S$ be a semiacyclic subset of $X$. We set
\[
  S' := S \cup \{a \in E : (a,p) > k\},
\]
so that
\[
  E \setminus S' = (X \setminus S) \cup \{a \in E : (a,p) < k\}.
\]

Assume for the sake of contradiction that $S' \subseteq E$ is not semiacyclic in $E$. Then we have some $a+b = c+d$ for $a,b \in S'$ and $c,d \in (E \cup \{0\}) \setminus S'$. Every $a \in S'$ satisfies $(a,p) \geq k$, with equality exactly for the elements of $S$. Every $c \in (E \cup \{0\}) \setminus S'$ satisfies $(c,p) \leq k$, since $(0,p) = 0 \leq k$. Here equality holds exactly for the elements of $X \setminus S$, and for $c = 0$ when $k = 0$. We get $2k \leq (a+b,p) = (c+d,p) \leq 2k$, so $a,b \in S$ and $c,d \in (X \cup \{0\}) \setminus S$, which contradicts $S$ being semiacyclic in $X$.

Now from \cref{thm:mainA}, since $S'$ is semiacyclic in $E$, there is some $x' \in V$ with $(a,x') > 1$ for $a \in S'$ and $(a,x') < 1$ for $a \in E \setminus S'$. Since $S \subseteq S'$ and $X \setminus S \subseteq E \setminus S'$, this implies that $S$ is a threshold set of $X$. This finishes the proof.
\end{proof}

For $p = 0$ and $k = 0$ we have $X = E$, and \cref{thm:slice} becomes the equivalence of (1) and (2) of \cref{thm:mainA}. For $k = 1$ and a fixed $p$, the sets $X$ that we get from the parabolic subsets $E$ are exactly the threshold sets of $U = \{a \in \Phi : (a,p) = 1\}$.

So for these sets of roots a function is a threshold function as soon as it is $2$-asummable. This is not true for Boolean functions in general \cite[Appendix~A]{Chiarelli-Milanic19}. It is also not true for an arbitrary set of roots. In type $A_2$ the set $E = S = \{\alpha_1,\alpha_2,-\theta\}$ is semiacyclic in $E$, but its three roots sum to zero, so it is not a threshold set of $E$.

\begin{figure}[ht]
  \centering
\begin{tikzpicture}[scale=1.3, >=stealth, line cap=round]
  \definecolor{rootA}{RGB}{0,114,178}
  \definecolor{rootB}{RGB}{213,94,0}
  \definecolor{rootC}{RGB}{0,158,115}
  \definecolor{rootD}{RGB}{204,121,167}
  \foreach \x/\y in {0/1, 0/-1, -1/0, -1/1, -1/-1}
    \draw[->, black!35, thick] (0,0) -- (\x,\y);
  \node[black!45, font=\footnotesize, above] at (0,1) {$e_2$};
  \node[black!45, font=\footnotesize, left] at (-1,0) {$-e_1$};
  \draw[dashed, black!60] (1,-1.55) -- (1,1.55) node[above, font=\footnotesize, black] {$(a,p)=1$};
  \draw[->, rootD, very thick] (0,0) -- (1,1)  node[right, font=\footnotesize, rootD!75!black] {$e_1+e_2$};
  \draw[->, rootC, very thick] (0,0) -- (1,0)  node[right, font=\footnotesize, rootC!75!black] {$e_1 = p$};
  \draw[->, rootA, very thick] (0,0) -- (1,-1) node[right, font=\footnotesize, rootA!75!black] {$e_1-e_2$};
  \fill (0,0) circle (1.2pt);
  \begin{scope}[shift={(3.1,0)}]
    \foreach \k/\a/\b/\c/\ok in {0/0/0/0/1, 1/1/0/0/1, 2/0/0/1/1, 3/1/1/0/1, 4/0/1/1/1, 5/1/1/1/1, 6/0/1/0/0, 7/1/0/1/0} {
      \pgfmathsetmacro{\xx}{0.42*\k + (\k > 5 ? 0.35 : 0)}
      \ifnum\ok=0 \fill[red!70!black, opacity=0.10, rounded corners=2pt] (\xx-0.16,-0.62) rectangle (\xx+0.16,0.62); \fi
      \ifnum\a=1 \fill[rootA] (\xx,-0.4) circle (0.075); \else \draw[rootA, line width=0.5pt, fill=white] (\xx,-0.4) circle (0.075); \fi
      \ifnum\b=1 \fill[rootC] (\xx,0) circle (0.075); \else \draw[rootC, line width=0.5pt, fill=white] (\xx,0) circle (0.075); \fi
      \ifnum\c=1 \fill[rootD] (\xx,0.4) circle (0.075); \else \draw[rootD, line width=0.5pt, fill=white] (\xx,0.4) circle (0.075); \fi
    }
    \node[font=\footnotesize, below] at (1.05,-0.75) {threshold sets};
    \node[font=\footnotesize, below] at (3.08,-0.75) {not $2$-asummable};
  \end{scope}
\end{tikzpicture}
  \caption{On the left are the three roots of $X = \{a \in \Phi : (a,p) = 1\}$ in type $B_2$ for $p = e_1$. On the right are the $8$ subsets of $X$, each as a column of dots for $e_1-e_2, e_1, e_1+e_2$ from bottom to top. The two shaded subsets are not $2$-asummable, and the other $6$ are threshold sets.}
  \label{fig:sliceB2}
\end{figure}
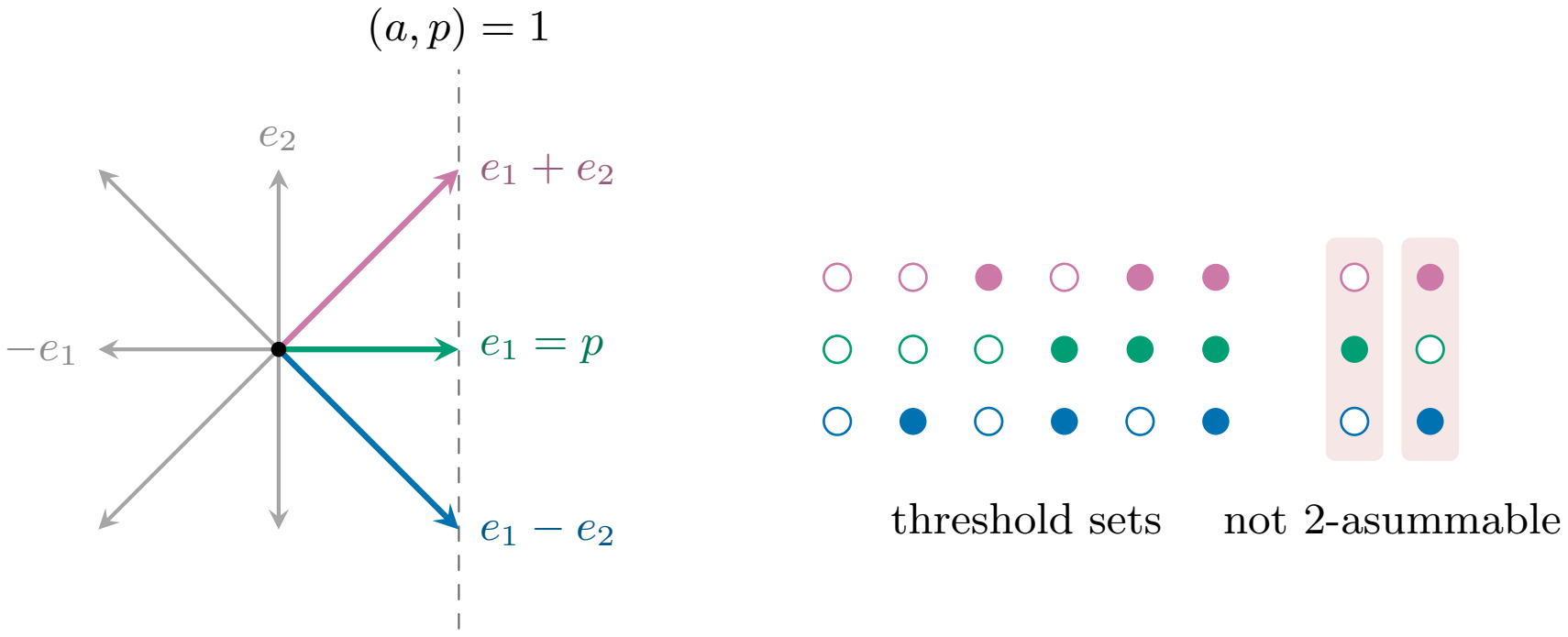

\begin{example}
\label{ex:B2slice}
Let $\Phi$ be of type $B_2$ with $E = \Phi$, $p = e_1$ and $k = 1$. Then $X = \{e_1-e_2,\ e_1,\ e_1+e_2\}$, three points on a line with $e_1$ in the middle (\cref{fig:sliceB2}). Of the $8$ subsets of $X$, the two subsets $\{e_1\}$ and $\{e_1-e_2,\ e_1+e_2\}$ are not semiacyclic in $X$, because of $e_1 + e_1 = (e_1-e_2) + (e_1+e_2)$, and the other $6$ are threshold sets of $X$. For type $A_2$ with $E = \Phi$ and $p$ with $(\alpha_1,p) = (\theta,p) = 1$ we get $X = \{\alpha_1,\theta\}$. These two roots are linearly independent, so every subset of $X$ is a threshold set of $X$.
\end{example}

\section{Further questions}
\label{sec:questions}

In our setup, we only use the hyperplanes of level $1$, the hyperplanes $H_{a,1}$ for $a \in E$. One can do the same with multiple levels and take the hyperplanes $H_{a,k}$ for $a \in E$ and $1 \leq k \leq m$. When $E = \Phi^+$ in type $A_{n-1}$ this is the extended Linial arrangement in the sense of \cite{Athanasiadis99}, and Hetyei described its regions using weighted digraphs that have no ascending cycle of length at most $4$ \cite[Theorem~6.5]{Hetyei25}. In our terms, such a cycle is a relation between at most $4$ roots, as in \cref{def:semiacyclic}.

However, this no longer holds in general. For example let $E = \Phi^+$ in type $D_4$ with $m = 2$. Consider the inequalities $2 > (a,x) > 1$ for $a \in \{e_1-e_3,\ e_2-e_3,\ e_2-e_4,\ e_2+e_4\}$ and $(a,x) < 1$ for the other positive roots. A computation shows that there is no relation with two points on each side as in \cref{def:semiacyclic}. Nevertheless these inequalities have no solution, because of the relation
\[
  (e_1-e_3) + (e_2-e_4) + (e_2+e_4) = (e_1+e_2) + (e_2-e_3),
\]
where the left side gives a value larger than $3$ and the right side gives a value smaller than $1+2$. So relations between at most $4$ roots do not suffice here.

\begin{question}
\label{q:levels}
Let $E$ be a parabolic subset of $\Phi$ and $m \geq 2$. Is there an analogue of \cref{thm:mainA} for the polyhedra cut out by the hyperplanes $H_{a,k}$ for $a \in E$ and $1 \leq k \leq m$? What relations between roots are needed to describe the full dimensional ones?
\end{question}

Our semiacyclic property is the $2$-asummable property in threshold logic, and by \cref{thm:mainA} and \cref{thm:slice} it describes the threshold functions for our sets of roots. In threshold logic one also has the $k$-asummable property for every $k$. The hyperplanes $H_{a,j}$ of level $j \geq 1$ fit the same model, since $(a,x) > j$ says that the point $a/j$ satisfies $(a/j,x) > 1$, and for a hyperplane of level $0$ one records the sign of $(a,x)$ instead. Hence the regions of other deformed arrangements, such as the extended Linial, Shi and Catalan arrangements of a root system, could be described in a similar way. For the Shi arrangement, the regions were described by Shi using sign types \cite[Theorem~2.1 and \S 6]{Shi87b}, see also \cite{Dorpalen-Barry-Stump25} for the regions inside each chamber.

\begin{question}
\label{q:asummable}
For which deformations of the Coxeter arrangement is there some $k$ such that the regions correspond exactly to the $k$-asummable functions on the corresponding set of points? Could we classify the arrangements for which $k$ is bounded (independent of the rank), and find the smallest such $k$?
\end{question}

\section*{Acknowledgements}
The author thanks Justin Lynd for proposing a question on abelian sets of roots and the Helly numbers of \cite{Hackney-Lynd25}, and for the correspondence that followed. The author studied alcoved polytopes as a tool for that question. This approach did not settle it, but it led to the results of this paper. The author also thanks Edward Richmond and Nathan Lesnevich for discussions on root systems during an ongoing project on Richardson varieties, which gave many of the ideas used here.

\section*{Use of AI tools}
The idea of alcoved polyhedra, the closedness with respect to the root subsystems given by two roots (the semiacyclic condition), the connection to tournaments and the main proof ideas were provided by the author. Claude (Anthropic, mainly the models Claude Fable 5.2 and Claude Opus 5.5) was used during the preparation of the manuscript to assist with technical details, mainly \cref{subsec:gordan}, the equivalent statements (3), (4) and (5) of \cref{thm:mainA}, the equivalent statement (2) of \cref{thm:W}, and \cref{subsec:bounded}. It was also used for the computations behind the examples, for the computer verifications, and for the preparation of the figures. It was also used to help check and polish most arguments.

After the manuscript was completed, it was also audited for errors using Open Math Model (SAIR Foundation, \url{https://www.openmathmodel.org/}). The explicit example in type $D_4$ in \cref{sec:questions} was found and verified by this audit. All AI-assisted arguments were independently verified and revised by the author. The author takes full responsibility for all content in this paper.

\printbibliography
\end{document}